\documentclass[12pt,a4paper,reqno,twoside]{amsart}

\usepackage[english]{babel}
\usepackage{stmaryrd}
\usepackage{dsfont}
\usepackage[symbol*,ragged]{footmisc}
\usepackage[colorlinks,linkcolor=red,anchorcolor=blue,citecolor=blue,urlcolor=blue]{hyperref}
\usepackage{color,xcolor}

\usepackage{geometry}
\usepackage{needspace}
\usepackage{amssymb}
\usepackage{amsmath}
\usepackage{mathrsfs}
\usepackage{amsfonts}
\usepackage{epsfig}

\usepackage{amsthm}
\usepackage{amsxtra}
\usepackage{bbding}
\usepackage{epsfig}
\usepackage{graphicx}
\usepackage{latexsym}
\usepackage{mathbbol}
\usepackage{bbold}

\usepackage{pifont}
\usepackage{wasysym}
\usepackage{skull}
\usepackage{float}

\DeclareSymbolFontAlphabet{\mathbb}{AMSb}
\DeclareSymbolFontAlphabet{\mathbbol}{bbold}

\usepackage{amscd}
\usepackage[all]{xy}
\allowdisplaybreaks[4]
\usepackage{setspace}

\theoremstyle{plain}
\newtheorem{theorem}{\normalfont\scshape Theorem}[section]
\newtheorem{proposition}{\normalfont\scshape Proposition}[section]
\newtheorem{lemma}[proposition]{\normalfont\scshape Lemma}

\newtheorem*{corollary*}{\normalfont\scshape Corollary}

\theoremstyle{remark}
\newtheorem*{remark*}{\normalfont\scshape Remark}
\newtheorem*{notation}{\normalfont\scshape Notation}

\numberwithin{equation}{section}
\addtocounter{footnote}{1}

\renewcommand{\footnoterule}{
  \kern -3pt
  \hrule width 2.5in height 0.4pt
  \kern 3pt
}

\makeatletter
\@ifundefined{MakeUppercase}{}{}
\makeatother

\begin{document}
	
\title[Bombieri--Vinogradov theorem over P--S sequence with well--factorable weights]
	  {Bombieri--Vinogradov type mean value theorem over Piatetski--Shapiro sequence with well--factorable weights}

\author[Linji Long, Jinjiang Li,  Min Zhang]
{Linji Long \quad \& \quad Jinjiang Li \quad \&  \quad  Min Zhang}

\address{[Linji Long] Department of Mathematics, China University of Mining and Technology,
	Beijing 100083, People's Republic of China}

\email{\textcolor{black}{linji.long.math@gmail.com}}

\address{[Jinjiang Li] (Corresponding author) Department of Mathematics, China University of Mining and Technology,
	Beijing 100083, People's Republic of China}

\email{\textcolor{black}{jinjiang.li.math@gmail.com}}

\address{[Min Zhang] College of Mathematical Science, Beijing Information Science and Technology University,
	Beijing 100192, People's Republic of China  }

\email{\textcolor{black}{min.zhang.math@gmail.com}}

\date{}

\footnotetext[1]{Jinjiang Li is the corresponding author. 

\quad\,\,
\textbf{MR(2020) Subject Classification}: 11L20, 11N05, 11N36, 11P32

}


\begin{abstract}
	In this paper, we establish a Bombieri--Vinogradov theorem
	for Piatetski--Shapiro primes with well--factorable weights.
	More precisely, for $0<\eta\leqslant1/50$ and $1-\eta^3/3<\gamma<1$,
	we obtain a level of distribution $1/2-\eta$
	for well--factorable weights of any fixed order. We also establish
	corresponding estimates for moduli
	with an additional prime factor
	and for bilinear convolutions arising
	from Chen's switching principle.
	As applications, we prove that, for $\gamma$ satisfying
	$0.9999865<\gamma<1$, there exist
	infinitely many primes $p$ such that
	$p+2$ belongs to the Piatetski--Shapiro
	sequence of type $\gamma$ with $\Omega(p+2)\leqslant2$, and there exist infinitely many
	Piatetski--Shapiro primes $p$ of type
	$\gamma$ such that $\Omega(p+2)\leqslant2$ .
\end{abstract}

\maketitle

\section{Introduction and main results}

\subsection{Piatetski--Shapiro primes in arithmetic progressions}

Let $\pi(x;q,l)$ denote the number of primes $p\leqslant x$
with $p\equiv l \pmod q$, and write $\pi(x)=\pi(x;1,0)$.
The Bombieri--Vinogradov theorem \cite{Bombieri-1965,Vinogradov-1965}
states that, for every $A>0$, there exists $B=B(A)>0$ such that
\begin{equation}\label{B-V-1965}
 \sum_{q\leqslant x^{1/2}(\log x)^{-B}}
 \max_{(l,q)=1}
 \bigg|\pi(x;q,l)-\frac{\pi(x)}{\varphi(q)}\bigg|
 \ll\frac{x}{(\log x)^A}.
\end{equation}
In many applications of sieve methods, it suffices to fix a nonzero
integer $l$ and to estimate the sum
\begin{equation}\label{classical-weighted-bv}
 \sum_{\substack{q\leqslant Q\\(q,l)=1}}
 \lambda(q)\bigg(\pi(x;q,l)-\frac{\pi(x)}{\varphi(q)}\bigg),
\end{equation}
where the weights $\lambda(q)$ arise from the sieve.
The factorization properties of these weights can be used to extend
the range of $Q$ beyond that in (\ref{B-V-1965}).

Following the definition of Fouvry and Iwaniec \cite{Fouvry-Iwaniec-1983}, we say
that a sequence $\lambda$ is well--factorable of level $Q\geqslant1$
and order $\kappa\in\mathbb N^+$ if, for every factorization
$Q=Q_1Q_2$ with $Q_1,Q_2\geqslant1$, there exist sequences
$\lambda_1,\lambda_2$, supported on $d\leqslant Q_1$ and
$d\leqslant Q_2$, respectively, such that
\begin{equation}\label{ps-weight-definition}
 \lambda(q)=\sum_{d_1d_2=q}\lambda_1(d_1)\lambda_2(d_2),
 \qquad
 |\lambda_i(d)|\leqslant\tau_\kappa(d)\quad(i=1,2),
\end{equation}
where $\tau_\kappa$ denotes the Dirichlet divisor function of
dimension $\kappa$.
In particular, $|\lambda(q)|\leqslant\tau_\kappa(q)$.
For well--factorable weights, Fouvry and Iwaniec
\cite{Fouvry-Iwaniec-1983} obtained a level of distribution
$9/17-\varepsilon$ for (\ref{classical-weighted-bv})
with a bound of order $x(\log x)^{-A}$. Later,
Bombieri--Friedlander--Iwaniec
\cite{Bombieri-Friedlander-Iwaniec-1986} improved this level to
$4/7-\varepsilon$.
For triply well--factorable weights, Maynard
\cite{Maynard-2025-II} obtained a level of distribution
$3/5-\varepsilon$, which was subsequently improved to
$66/107-\varepsilon$ by Lichtman
\cite{Lichtman-2023-Goldbach} and to $5/8-\varepsilon$
by Pascadi \cite{Pascadi-2025}.
For suitable weights from the linear sieve, Maynard
\cite{Maynard-2025-II} and Lichtman \cite{Lichtman-2025}
obtained the levels of distribution $7/12-\varepsilon$
and $10/17-\varepsilon$, respectively,
the latter using a modification of the linear sieve.
Pascadi \cite{Pascadi-2025} obtained a level of distribution
$3/5-\varepsilon$ for well--factorable upper bound linear
sieve weights.

In this paper, we investigate the distribution of
Piatetski--Shapiro primes in arithmetic progressions with
well--factorable weights on the moduli.
For $1/2<\gamma<1$, we call a prime of the form
$p=[n^{1/\gamma}]$ with $n\in\mathbb N^+$ a Piatetski--Shapiro
prime of type $\gamma$, where $[t]$ denotes the integral part
of $t$.
We write
\begin{equation*}
 \pi_\gamma(x;q,l)=
 \sum_{\substack{p\leqslant x\\p\equiv l \!\!\!\! \pmod q\\
 p=[n^{1/\gamma}]}}1,
 \qquad
 \pi_\gamma(x)=\pi_\gamma(x;1,0).
\end{equation*}
Piatetski--Shapiro \cite{Piatetski-Shapiro-1953} established the
asymptotic formula
\begin{equation}\label{PS-asymp}
 \pi_\gamma(x)=\frac{x^\gamma}{\log x}(1+o(1))
\end{equation}
for $11/12<\gamma<1$.
Rivat and Sargos \cite{Rivat-Sargos-2001} extended the admissible
range in (\ref{PS-asymp}) to $2426/2817<\gamma<1$.
Moreover, Rivat and Wu \cite{Rivat-Wu-2001} obtained a lower bound
of the expected order of magnitude for $205/243<\gamma<1$.

Following the work of Leitmann \cite{Leitmann-1977}, in 2003,
Peneva \cite{Peneva-2003} established a Bombieri--Vinogradov type
estimate for Piatetski--Shapiro primes of the form
\begin{equation}\label{Peneva-mean}
 \sum_{\substack{q\leqslant x^\xi\\(q,l)=1}}
 \bigg|\pi_\gamma(x;q,l)-\frac{\pi_\gamma(x)}{\varphi(q)}\bigg|
 \ll\frac{x^\gamma}{(\log x)^A},
\end{equation}
where $l\neq0$ is fixed, $A>0$ is arbitrary, and
\begin{equation*}
 \xi=\frac{5\gamma}{4}-\frac{13}{12}-\varepsilon
 \qquad\bigg(\frac{608}{675}<\gamma<1\bigg).
\end{equation*}
The exponent approaches $1/6$ as $\gamma\to1$ and $\varepsilon\to0$. In 2018, Lu \cite{Lu-2018} established (\ref{Peneva-mean}) with
\begin{equation*}
 \xi=\frac{13\gamma-12}{4}-\varepsilon
 \qquad\bigg(\frac{12}{13}<\gamma<1\bigg),
\end{equation*}
which approaches $1/4$ as $\gamma\to1$ and $\varepsilon\to0$. In 2022, Li--Zhang--Xue \cite{Li-Zhang-Xue-2022} subsequently stated
(\ref{Peneva-mean}) with
\begin{equation*}
 \xi=\frac{129\gamma}{4}-\frac{255}{8}-\varepsilon
 \qquad\bigg(\frac{85}{86}<\gamma<1\bigg).
\end{equation*}
Li--Xue--Zhang \cite{Li-Xue-Zhang-2024} claimed a more general
estimate for convolutions restricted to the Piatetski--Shapiro
sequence, with a distribution exponent approaching $9/19$.
However, the Type II argument in the latter paper \cite{Li-Xue-Zhang-2024} contains an
incorrect estimate for a sum over least common multiples.
We discuss this point below.

\subsection{Bombieri--Vinogradov estimates with well--factorable weights}

Our first result is a weighted analogue of (\ref{Peneva-mean})
in which the exponent of distribution can be taken arbitrarily
close to $1/2$ as $\gamma$ approaches $1$.

\begin{theorem}\label{ps-standard-bv}
 Let $l$ be a fixed nonzero integer and $\kappa\in\mathbb N^+$.
 Suppose that
 \begin{equation*}
  0<\eta\leqslant\frac1{50},\qquad
  1-\frac{\eta^3}{3}<\gamma<1.
 \end{equation*}
 Then, for every $A>0$, uniformly for $1\leqslant Q\leqslant
 x^{1/2-\eta}$ and all well--factorable weights $\lambda$ of level
 $Q$ and order $\kappa$, we have
 \begin{equation}\label{Thm-1-eq}
  \sum_{\substack{q\leqslant Q\\(q,l)=1}}
  |\lambda(q)|
  \bigg|\pi_\gamma(x;q,l)-\frac{\pi_\gamma(x)}{\varphi(q)}\bigg|
  \ll\frac{x^\gamma}{(\log x)^A}.
 \end{equation}
\end{theorem}

Theorem \ref{ps-standard-bv} yields a level of distribution
$1/2-\eta$ for Piatetski--Shapiro primes with well--factorable
weights of any fixed order. In contrast to the signed average in (\ref{classical-weighted-bv}),
(\ref{Thm-1-eq}) controls a weighted sum of the absolute errors.
In particular, (\ref{Thm-1-eq}) also bounds the signed average
with weights $\lambda(q)\omega(q)$ for any $|\omega(q)|\leqslant1$.

We next establish a more general distribution theorem for
primes and bilinear convolutions subject to a shifted
Piatetski--Shapiro condition.
The former includes moduli with a prescribed additional prime
factor, and the latter is needed in applications of Chen's
switching principle.
Let $\mathds{1}_\gamma$ denote the characteristic function of
$\{[n^{1/\gamma}]:n\in\mathbb N^+\}$, and put
\begin{equation*}
 f_\gamma(t)=(t+1)^\gamma-t^\gamma,
 \qquad P(z)=\prod_{2<p<z}p.
\end{equation*}
For a coefficient sequence $\alpha(n)$ supported on a dyadic
interval of scale $N$, we use the following form of the
Siegel--Walfisz condition (e.g., see Definition 2.5 of Polymath \cite{Polymath-2014})
\begin{equation}\label{ps-sw}
 \sum_{\substack{n\in J\\ n\equiv s \!\!\!\! \pmod q\\(n,r)=1}}\alpha(n)
 -\frac{1}{\varphi(q)}
 \sum_{\substack{n\in J\\(n,qr)=1}}\alpha(n)
 \ll\tau_2(qr)^C N(\log X)^{-A},
\end{equation}
where $C$ is fixed, and the estimate holds for every $A>0$, all
$q,r\geqslant1$, all reduced residue classes $s\pmod q$, and
all subintervals $J$ of the supporting dyadic interval.

\begin{theorem}\label{Theorem-1}
 Let $l$ be a fixed nonzero integer, $b$ a fixed integer and
 $\kappa\in\mathbb N^+$. Suppose that
 \begin{equation*}
  0<\eta\leqslant\frac1{50},\qquad
  1-\frac{\eta^3}{3}<\gamma<1.
 \end{equation*}
 Let $I\subset[X/4,4X]$ be an interval and
 $1\leqslant D\leqslant X^{1/2-\eta}$.
 Then, for every $A>0$, the following estimates hold.

 \noindent\emph{(i)}
 Let $2\leqslant z<w\leqslant X^{1/3-\eta}$, and suppose that
 either $\mathcal U=\{1\}$ or
 \begin{equation*}
  \mathcal U\subseteq
  \{p>2:z\leqslant p<w,\ p\leqslant D,\ (p,l)=1\}.
 \end{equation*}
 For each $a\in\mathcal U$, let $\lambda_a$ be a well--factorable
 weight of level $D/a$ and order $\kappa$, and let
 $|\omega_a(d)|\leqslant1$.
 If $a>1$, assume further that $\omega_a(d)=0$ unless $d\mid P(z)$.
 Then one has
 \begin{equation*}
  \sum_{a\in\mathcal U}
  \Bigg|
  \sum_{\substack{d\leqslant D/a\\(d,l)=1}}
  \lambda_a(d)\omega_a(d)
  \Bigg(
  \sum_{\substack{p\in I\\p\equiv l \!\!\!\! \pmod{ad}}}
  \mathds{1}_\gamma(p+b)
  -\frac1{\varphi(ad)}\sum_{p\in I}f_\gamma(p+b)
  \Bigg)\Bigg|
  \ll X^\gamma(\log X)^{-A}.
 \end{equation*}

 \noindent\emph{(ii)}
 Let $g(k)=\sum_{mn=k}a_mb_n$ for $k\in I$, with $g(k)=0$
 otherwise. Suppose that $a_m$ and $b_n$ are supported on dyadic
 intervals of scales $M$ and $N$, respectively, with
 \begin{equation*}
  MN\asymp X,\qquad \min(M,N)\gg X^{3/10}.
 \end{equation*}
 Assume that both coefficient sequences are bounded by fixed
 powers of $\tau_2$, and that at least one satisfies the
 Siegel--Walfisz condition (\ref{ps-sw}) at its own scale.
 Let $\lambda_1$ be a well--factorable weight of level $D$ and
 order $\kappa$, and let $|\omega_1(d)|\leqslant1$.
 Then one has
 \begin{equation*}
  \sum_{\substack{d\leqslant D\\(d,l)=1}}
  \lambda_1(d)\omega_1(d)
  \Bigg(
  \sum_{k\equiv l \!\!\!\! \pmod d}g(k)\mathds{1}_\gamma(k+b)
  -\frac1{\varphi(d)}\sum_{(k,d)=1}g(k)f_\gamma(k+b)
  \Bigg)
  \ll X^\gamma(\log X)^{-A}.
 \end{equation*}
\end{theorem}

In the preceding approaches, the main restriction on the
distribution exponent in (\ref{Peneva-mean}) comes from the
Type II sums.
In Section 3 of Li--Xue--Zhang \cite{Li-Xue-Zhang-2024}, the estimate
\begin{equation*}
 \sum_{d_1\leqslant D}\sum_{d_2\leqslant D}
 [d_1,d_2]^{\kappa-\ell}\ll D^{1+\kappa-\ell}
\end{equation*}
is used for an exponent pair $(\kappa,\ell)$.
In fact, for $0<\kappa<\ell<1$, we have
\begin{equation}\label{ps-lcm-correction}
 \sum_{d_1\leqslant D}\sum_{d_2\leqslant D}
 [d_1,d_2]^{\kappa-\ell}\asymp D^{2(1+\kappa-\ell)}.
\end{equation}
The lower bound follows from $[d_1,d_2]\leqslant D^2$.
For the upper bound, grouping the terms according to
$(d_1,d_2)=r$ yields
\begin{equation*}
 \sum_{d_1\leqslant D}\sum_{d_2\leqslant D}
 [d_1,d_2]^{\kappa-\ell}
 \leqslant\sum_{r\leqslant D}r^{\kappa-\ell}
 \bigg(\sum_{k\leqslant D/r} k^{\kappa-\ell}\bigg)^2
 \ll D^{2(1+\kappa-\ell)}.
\end{equation*}
With this correction, the lower endpoint for $M$ in their Type II
argument becomes
\begin{equation*}
 X^{((\kappa+2)(1-\gamma)+2(1+\kappa-\ell)\xi)/(1-\ell)+\varepsilon}.
\end{equation*}
The decomposition in \cite[Lemma 5.1]{Li-Xue-Zhang-2024} requires
this endpoint to be below $X^{2/3}$, so even as $\gamma\to1$
the argument is restricted by
\begin{equation*}
 \xi<\frac{1-\ell}{3(1+\kappa-\ell)}<\frac13.
\end{equation*}
For the exponent pair $(\kappa,\ell)=(1/30,13/15)$ used in
\S5 of \cite{Li-Xue-Zhang-2024}, the corrected lower endpoint is
\begin{equation*}
X^{(61(1-\gamma)+10\xi)/4+\varepsilon}.
\end{equation*}
Thus this argument requires $\xi<4/15$ even as $\gamma\to1$,
whereas the claimed distribution exponent approaches $9/19$.

In our treatment of the Type II sums, we factor the modulus
$d=qr$ before applying Cauchy's inequality.
The resulting congruences are
\begin{equation*}
 mn_1\equiv l\pmod{aqr_1},\qquad
 mn_2\equiv l\pmod{aqr_2}.
\end{equation*}
When these congruences are compatible, the variable $m$ lies in a
single residue class modulo $aq[r_1,r_2]$, rather than modulo the
least common multiple of two independently varying moduli.
By choosing the ranges of $q$ and $r$ appropriately, we obtain
exponential sums over progressions of sufficient length to apply
Heath--Brown's higher derivative estimate \cite{Heath-Brown-2017}.

\subsection{Applications to Chen's theorem}

Let $\mathcal P_r$ denote an integer with at most $r$ prime
factors, counted with multiplicity, and let $\Omega(n)$ denote
the total number of prime factors of $n$, counted with multiplicity.
Chen \cite{Chen-1966,Chen-1973} proved that every sufficiently
large even integer $N$ can be represented as $N=p+\mathcal P_2$,
and that there exist infinitely many primes $p$ such that
$p+2=\mathcal P_2$.
His weighted sieve and switching principle require mean value
estimates for primes and certain convolutions in arithmetic
progressions. Pan and Ding \cite{Pan-Ding-1975-1,Pan-Ding-1975-2,Pan-Ding-1979}
established generalizations of the Bombieri--Vinogradov theorem
which include the estimates arising from Chen's switching principle.

For Piatetski--Shapiro primes, Peneva \cite{Peneva-2003} applied
(\ref{Peneva-mean}) to show that every sufficiently large even
integer can be written as the sum of a Piatetski--Shapiro prime
of type $\gamma$ and a $\mathcal P_7$ for $0.9854<\gamma<1$.
Wang and Cai \cite{Wang-Cai-2011} proved that there exist
infinitely many Piatetski--Shapiro primes $p$ of type $\gamma$
such that $p+2=\mathcal P_5$ for $29/30<\gamma<1$.
Lu \cite{Lu-2018} obtained $p+2=\mathcal P_4$ for
$0.9993<\gamma<1$, and Li--Zhang--Xue \cite{Li-Zhang-Xue-2022}
subsequently studied the corresponding $\mathcal P_3$ problem.
Li--Xue--Zhang \cite{Li-Xue-Zhang-2024} claimed two
Piatetski--Shapiro analogues of Chen's theorem, but their
application relies on the distribution estimate discussed above.

For the range $0.9999865<\gamma<1$, we establish two kinds of levels of distribution
$0.46963$ and $0.4847$, respectively, for prime sums and  convolution sums arising from Chen's
switching process in Proposition \ref{ps-application}.
These two estimates, together with Chen's weighted sieve, yield
the following results.

\begin{theorem}\label{Theorem-2}
 Suppose that $0.9999865<\gamma<1$. Then
 \begin{equation*}
  \sum_{\substack{x/2<p\leqslant x\\
    \mathds{1}_\gamma(p+2)=1\\\Omega(p+2)\leqslant2}}1
  \gg \frac{x^\gamma}{(\log x)^2}.
 \end{equation*}
 In particular, there exist infinitely many primes $p$ such that
 $p+2=\mathcal P_2$, where $\mathcal P_2$ belongs to the
 Piatetski--Shapiro sequence of type $\gamma$.
\end{theorem}

\begin{theorem}\label{Theorem-3}
 Suppose that $0.9999865<\gamma<1$. Then
 \begin{equation*}
  \sum_{\substack{x/2<p\leqslant x\\
    \mathds{1}_\gamma(p)=1\\\Omega(p+2)\leqslant2}}1
  \gg \frac{x^\gamma}{(\log x)^2}.
 \end{equation*}
 In particular, there exist infinitely many Piatetski--Shapiro
 primes $p$ of type $\gamma$ such that $p+2=\mathcal P_2$.
\end{theorem}

The rest of the paper is organized as follows.
In Section \ref{Preliminary}, we reduce the distribution
estimates to exponential sums.
Sections \ref{se-type-II} and \ref{se-type-I} are devoted to dealing with the
estimation of Type II and Type I sums, respectively.
We establish the distribution estimates in Section \ref{se-bv}
and complete the proofs of Theorem \ref{Theorem-2} and
Theorem \ref{Theorem-3} in the last two sections.

\begin{notation}
 Throughout this paper, $x$ and $X$ are sufficiently large
 real numbers, and $\varepsilon$ denotes a sufficiently small
 positive number which may vary between occurrences.
 The letter $p$, with or without subscripts, always denotes a
 prime number. In the modulus factorizations, $q$ and $r$ are
 positive integers.
 We use $[t]$, $\{t\}$ and $\|t\|$ to denote the integral part,
 the fractional part and the distance from $t$ to the nearest
 integer, respectively.
 As usual, $\varphi(n)$, $\Lambda(n)$, $\tau_r(n)$ and $\mu(n)$
 denote Euler's function, von Mangoldt's function, the Dirichlet
 divisor function of dimension $r$ and M\"obius' function,
 respectively.
 We write $(m_1,\ldots,m_k)$ and $[m_1,\ldots,m_k]$ for the
 greatest common divisor and the least common multiple of
 $m_1,\ldots,m_k$, respectively.
 We put $e(t)=\exp(2\pi it)$ and
 $\psi(t)=t-[t]-1/2$.
 The notation $n\sim X$ means that $n$ runs through a subinterval
 of $(X,2X]$, whose endpoints may vary between occurrences and
 may depend on the outer summation variables.
 The notation $f\ll g$ means $f=O(g)$, and $f\asymp g$ means
 $f\ll g$ and $g\ll f$.
 Unless otherwise stated, the implied constants
 may depend on fixed parameters, but not on the modulus weights.
\end{notation}

\section{Preliminaries}\label{Preliminary}

Fix $l\in\mathbb Z\setminus\{0\}$, $b\in\mathbb Z$ and
$1/2<\gamma<1$.
Let $I\subset[X/4,4X]$ be an interval and let $g(k)$
be a sequence supported on $I$ with
$g(k)\ll\tau_r(k)$ for some fixed positive integer $r$.
 Put
\begin{equation}\label{ps-error}
	\mathcal E_g(q)
	=\sum_{k\equiv l \!\!\!\! \pmod q}
	g(k)\mathds{1}_\gamma(k+b)
	-\frac1{\varphi(q)}
	\sum_{(k,q)=1}g(k)f_\gamma(k+b).
\end{equation}
In the prime case, let $g$ be the characteristic function of
 the primes in $I$, and let $\mathcal U$, $\lambda_a$ and $\omega_a$
 be as in Theorem \ref{Theorem-1}(i) or Proposition \ref{ps-application}(i).
 In the convolution case, take $g$ as in part (ii) of either result and
 $\mathcal U=\{1\}$. In both cases, it suffices to prove
\begin{equation}\label{ps-local-prime-bound}
	\sum_{a\in\mathcal U}
	\bigg|\sum_{\substack{d\leqslant D/a\\(d,l)=1}}
	\lambda_a(d)\omega_a(d)
	\mathcal E_g(ad)\bigg|
	\ll X^\gamma(\log X)^{-A}.
\end{equation}
For every positive integer $k$, we have
\begin{align}
	\mathds{1}_\gamma(k)
	= & \,\,[-k^\gamma]-[-(k+1)^\gamma]
	\nonumber\\
	= & \,\,f_\gamma(k)
	+\psi(-(k+1)^\gamma)-\psi(-k^\gamma).
	\label{ps-floor}
\end{align}
Inserting (\ref{ps-floor}) into
(\ref{ps-error}), we obtain
\begin{align*}
	\mathcal E_g(q)
	= & \,\, \sum_{k\equiv l \!\!\!\! \pmod q}
	g(k)f_\gamma(k+b)
	-\frac1{\varphi(q)}
	\sum_{(k,q)=1}g(k)f_\gamma(k+b)\\
	& \,\,+\sum_{k\equiv l \!\!\!\! \pmod q}g(k)
	\big(\psi(-(k+b+1)^\gamma)
	-\psi(-(k+b)^\gamma)\big).\\
	=: & \,\, \mathcal E_g^{(1)}(q) + \mathcal E_g^{(2)}(q).
\end{align*}
For any fixed integer $b$ and $t\asymp X$, we have
\begin{equation}\label{ps-smooth-weight}
	f_\gamma(t+b)
	=\gamma t^{\gamma-1}+O(X^{\gamma-2}),
	\qquad
	f_\gamma'(t+b)\ll X^{\gamma-2}.
\end{equation}
In the prime case, we apply the classical
Bombieri--Vinogradov theorem.
In the convolution case, we apply Theorem 2.9 of
Polymath \cite{Polymath-2014}, with the restriction
$mn\in J$ for any subinterval $J\subset I$ treated
as on pp.~2088--2089 of the same paper.
In both cases, by partial summation and
(\ref{ps-smooth-weight}), we obtain
\begin{equation}\label{ps-smooth-unweighted}
	\sum_{\substack{q\leqslant D\\(q,l)=1}}
	|\mathcal E_g^{(1)}(q)|
	\ll X^\gamma(\log X)^{-A}.
\end{equation}
On the other hand, it follows from (\ref{ps-smooth-weight})
and the standard divisor estimates that
\begin{align}
	\sum_{\substack{q\leqslant D\\(q,l)=1}}
	\tau_\kappa(q)^2|\mathcal E_g^{(1)}(q)|
	\leqslant & \,\,
	\sum_{\substack{q\leqslant D\\(q,l)=1}}
	\tau_\kappa(q)^2
	\bigg(
	\sum_{\substack{k\in I\\k\equiv l \!\!\!\! \pmod q}}
	|g(k)|f_\gamma(k+b)
	+\frac1{\varphi(q)}
	\sum_{\substack{k\in I\\(k,q)=1}}
	|g(k)|f_\gamma(k+b)
	\bigg)
	\nonumber\\
	\ll & \,\, X^{\gamma-1}
	\sum_{k\asymp X}|g(k)|
	\bigg(
	\sum_{q\mid k-l}\tau_\kappa(q)^2
	+\sum_{q\leqslant D}
	\frac{\tau_\kappa(q)^2}{\varphi(q)}
	\bigg)
	\ll  X^\gamma(\log X)^C,
	\label{ps-smooth-moment}
\end{align}
where $C>0$ is a fixed constant.
Since $a\geqslant z$ is prime and $d|P(z)$
when $a>1$, each modulus $ad$ occurs at
most once. Combining (\ref{ps-smooth-unweighted})
and (\ref{ps-smooth-moment}) by Cauchy's
inequality, we obtain
\begin{align}
	\sum_{a\in\mathcal U}
	\bigg|
	\sum_{\substack{d\leqslant D/a\\(d,l)=1}}
	\lambda_a(d)\omega_a(d)
	\mathcal E_g^{(1)}(ad)\bigg|
	\leqslant
	\sum_{\substack{q\leqslant D\\(q,l)=1}}
	\tau_\kappa(q)|\mathcal E_g^{(1)}(q)|
	\ll  X^\gamma(\log X)^{-A}.
	\label{ps-smooth-weighted}
\end{align}

It remains to consider $\mathcal E_g^{(2)}(q)$.
For every integer $H\geqslant1$, uniformly for
$t\in\mathbb R$, the well-known truncated Fourier expansion of $\psi$
(e.g., see on p. 245 of Heath--Brown \cite{Heath-Brown-1983}) gives
\begin{align}
	\psi(t)
	= & \,\,-\sum_{0<|h|\leqslant H}
	\frac{e(ht)}{2\pi ih}+O(E(t,H)),
	\label{ps-fourier-main}\\
	E(t,H)
	= & \,\,\min\bigg(1,\frac1{H\|t\|}\bigg)
	=\sum_{h=-\infty}^{\infty}b_he(ht),
	\nonumber
\end{align}
where
\begin{equation*}
	b_0\ll\frac{\log(2H)}H,
	\qquad
	b_h\ll\min\bigg(\frac1{|h|},\frac H{|h|^2}\bigg)
	\quad(h\ne0).
\end{equation*}
We take $H=[X^{1-\gamma+2\varepsilon}]$.
Inserting (\ref{ps-fourier-main}) into
the definition of $\mathcal E_g^{(2)}(q)$,
we obtain
\begin{align}
	\mathcal E_g^{(2)}(q)
	= & \,\,\frac{1}{2\pi i}
	\sum_{0<|h|\leqslant H}\frac1h
	\sum_{\substack{k\in I\\k\equiv l \!\!\!\! \pmod q}}
	g(k)\big(
	e(-h(k+b)^\gamma)
	-e(-h(k+b+1)^\gamma)
	\big)
	\nonumber\\
	& \,\,+O\bigg(
	\max_{j=0,1}
	\sum_{\substack{k\in I\\k\equiv l \!\!\!\! \pmod q}}
	|g(k)|E(-(k+b+j)^\gamma,H)
	\bigg).
	\label{ps-fourier-truncation}
\end{align}
For $j=0,1$, the contribution of the truncation error
in (\ref{ps-fourier-truncation}) to (\ref{ps-local-prime-bound}) satisfies
\begin{align}
	& \,\,\sum_{a\in\mathcal U}
	\sum_{\substack{d\leqslant D/a\\(d,l)=1}}
	|\lambda_a(d)\omega_a(d)|
	\sum_{\substack{k\in I\\k\equiv l \!\!\!\! \pmod{ad}}}
	|g(k)|E\big(-(k+b+j)^\gamma,H\big)
	\nonumber\\
	\leqslant & \,\,
	\sum_{k\in I}|g(k)|
	E\big(-(k+b+j)^\gamma,H\big)
	\sum_{a\in\mathcal U}
	\sum_{\substack{d\leqslant D/a\\
			ad\mid k-l}}|\lambda_a(d)|
	\nonumber\\
	\ll & \,\,
	X^{\varepsilon/4}
	\sum_{k\in I}E\big(-(k+b+j)^\gamma,H\big).
	\label{ps-trunc-reorder}
\end{align}
By the van der Corput second derivative estimate
(see, e.g., Theorem 2.2 of Graham and Kolesnik \cite{Graham-Kolesnik-1991}), we have
\begin{equation*}
	\sum_{k\in I}e\big(h(k+b+j)^\gamma\big)
	\ll |h|^{1/2}X^{\gamma/2}
	+|h|^{-1/2}X^{1-\gamma/2}
	\qquad(h\ne0).
\end{equation*}
For $\gamma>2/3$, it follows that
\begin{align*}
	\sum_{k\in I}E(-(k+b+j)^\gamma,H)
	\ll & \,\,|b_0|X
	+\sum_{h\ne0}|b_h|
	\bigg|\sum_{k\in I}
	e(-h(k+b+j)^\gamma)\bigg|\\
	\ll & \,\,\frac{X\log(2H)}H
	+\sum_{1\leqslant h\leqslant H}\frac{1}{h}
	\Big(h^{1/2}X^{\gamma/2}
	+h^{-1/2}X^{1-\gamma/2}\Big)\\
	& \,\,+H\sum_{h>H}\frac1{h^2}
	\Big(h^{1/2}X^{\gamma/2}
	+h^{-1/2}X^{1-\gamma/2}\Big)\\
	\ll & \,\,\frac{X\log(2H)}H
	+X^{\gamma/2}H^{1/2}
	+X^{1-\gamma/2}\\
	\ll & \,\,
	\big(X^{\gamma-2\varepsilon}
	+X^{1/2+\varepsilon}
	+X^{1-\gamma/2}\big)\log X\\
	\ll & \,\,X^{\gamma-3\varepsilon/2},
\end{align*}
which combined with (\ref{ps-trunc-reorder}) yields
\begin{equation*}
	\sum_{a\in\mathcal U}
	\sum_{\substack{d\leqslant D/a\\(d,l)=1}}
	|\lambda_a(d)\omega_a(d)|
	\sum_{\substack{k\in I\\
			k\equiv l \!\!\!\! \pmod{ad}}}
	|g(k)|E\big(-(k+b+j)^\gamma,H\big)
	\ll X^{\gamma-\varepsilon}.
\end{equation*}
Therefore it suffices to show that
\begin{equation}\label{ps-single-frequency}
	T:=\max_{j=0,1}
	\bigg|
	\sum_{\substack{d\leqslant D/a\\(d,l)=1}}
	\lambda_a(d)\omega_a(d)
	\sum_{\substack{k\in J\\k\equiv l \!\!\!\! \pmod{ad}}}
	g(k)e\big(h(k+b+j)^\gamma\big)
	\bigg|
	\ll \frac{X^{\gamma-\varepsilon}}{a}
\end{equation}
holds uniformly for $a\in\mathcal U$,
$0<|h|\leqslant H$ and all subintervals
$J$ of $I$. Indeed, the total contribution of the upper bound estimate on the right-hand side of $T$ in (\ref{ps-single-frequency}) to (\ref{ps-local-prime-bound}) gives
\begin{align*}
	\ll \sum_{a\in\mathcal U}
	\sum_{0<|h|\leqslant H}
	\frac{X^{\gamma-\varepsilon}}{a|h|}
	\ll X^{\gamma-\varepsilon}
	(\log X)^2
	\ll X^{\gamma-\varepsilon/2}.
\end{align*}

In the prime case, since $a\leqslant X^{1/3}$ and $\gamma>5/6$,
for each fixed $a\in\mathcal U$ the contribution of higher prime powers
to (\ref{ps-single-frequency}) satisfies
\begin{align*}
	\sum_{\substack{d\leqslant D/a\\(d,l)=1}}
	|\lambda_a(d)\omega_a(d)|
	\sum_{\substack{\nu\geqslant2\\ p^\nu\in J\\
			p^\nu\equiv l \!\!\!\! \pmod{ad}}}\log p
	\ll \sum_{\substack{\nu\geqslant2\\p^\nu\asymp X}}
	(\log p)\tau_{\kappa+1}(|p^\nu-l|)
	\ll X^{1/2+\varepsilon/4}
	\ll \frac{X^{\gamma-\varepsilon}}{a}.
\end{align*}
Hence, by partial summation, it suffices
to establish (\ref{ps-single-frequency})
with $g(k)=\Lambda(k)$.
Applying Vaughan's identity \cite{Vaughan-1975} and
splitting the second sum at $m=X^{1/3}$, we obtain
\begin{equation*}
	T \ll |T_1|+|T_2^{(1)}|+|T_2^{(2)}|+|T_3|,
\end{equation*}
where, with $|a_2(m)|\leqslant\log m$ and
$|a_3(m)|\leqslant\tau_2(m)$, we have

\begin{align*}
	T_1
	= & \,\,\sum_{\substack{d\leqslant D/a\\(d,l)=1}}
	\lambda_a(d)\omega_a(d)
	\sum_{m\leqslant X^{1/3}}\mu(m)
	\sum_{\substack{mn\in J\\
			mn\equiv l \!\!\!\! \pmod{ad}}}
	(\log n)e\big(h(mn+b+j)^\gamma\big),\\
	T_2^{(1)}
	= & \,\,\sum_{\substack{d\leqslant D/a\\(d,l)=1}}
	\lambda_a(d)\omega_a(d)
	\sum_{m\leqslant X^{1/3}}a_2(m)
	\sum_{\substack{mn\in J\\
			mn\equiv l \!\!\!\! \pmod{ad}}}
	e\big(h(mn+b+j)^\gamma\big),\\
	T_2^{(2)}
	= & \,\,\sum_{\substack{d\leqslant D/a\\(d,l)=1}}
	\lambda_a(d)\omega_a(d)
	\sum_{X^{1/3}<m\leqslant X^{2/3}}a_2(m)
	\sum_{\substack{mn\in J\\
			mn\equiv l \!\!\!\! \pmod{ad}}}
	e\big(h(mn+b+j)^\gamma\big),\\
	T_3
	= & \,\,\sum_{\substack{d\leqslant D/a\\(d,l)=1}}
	\lambda_a(d)\omega_a(d)
	\sum_{m>X^{1/3}}a_3(m)
	\sum_{\substack{n>X^{1/3}\\mn\in J\\
			mn\equiv l \!\!\!\! \pmod{ad}}}
	\Lambda(n)e\big(h(mn+b+j)^\gamma\big).
\end{align*}
The sums $T_1$ and $T_2^{(1)}$ are of Type I
and the remaining two sums $T_2^{(2)}$ and $T_3$ are of Type II.
Thus,  the sums take the form
\begin{equation}\label{ps-vaughan-block}
	\sum_{\substack{d\leqslant D/a\\(d,l)=1}}
	\lambda_a(d)\omega_a(d)
	\sum_{m\sim M}
	\sum_{\substack{n\sim N\\ mn\in J\\
			mn\equiv l \!\!\!\! \pmod{ad}}}
	a_mb_n e\big(h(mn+b+j)^\gamma\big),
\end{equation}
where $MN\asymp X$, $a_m,b_n\ll X^\varepsilon$
for every $\varepsilon>0$, and
\begin{equation}\label{ps-vaughan-ranges}
	\begin{array}{ll}
		\text{\rm Type I:}&
		M\ll X^{1/3},\quad
		b_n=1\ \text{or}\ \log n,\\[3pt]
		\text{\rm Type II:}&
		M\geqslant N\gg X^{1/3}.
	\end{array}
\end{equation}
In the convolution case, the sum in
(\ref{ps-single-frequency}) already has
the form (\ref{ps-vaughan-block}) with
$a=1$ and, after interchanging the
factors if necessary,
$M\geqslant N\gg X^{3/10}$.

\section{Estimate of Type II Sums}\label{se-type-II}

We retain the notation and coefficient bounds of Section \ref{Preliminary}. For fixed $j\in\{0,1\}$, we write the Type II sum in (\ref{ps-vaughan-block}) as
\begin{equation}\label{ps-type-ii-sum}
 \Sigma_{II}(a,h)=
 \sum_{\substack{d\leqslant D/a\\(d,l)=1}}\lambda_a(d)\omega_a(d)
 \sum_{m\sim M}
 \sum_{\substack{n\sim N\\ mn\in J\\mn\equiv l \!\!\!\! \pmod{ad}}}
 a_m b_n e\big(h(mn+b+j)^\gamma\big).
\end{equation}

\begin{lemma}\label{ps-hb-derivative}
	Let $k\geqslant3$ be an integer, and let
	$f$ be a real-valued function with $k$
	continuous derivatives on an interval
	$J$ of length at most $N$, where $N\geqslant1$.
	Suppose that
	\begin{equation*}
		0<\lambda_k\leqslant |f^{(k)}(t)|
		\leqslant A\lambda_k
		\qquad(t\in J)
	\end{equation*}
	for some $\lambda_k>0$ and fixed $A\geqslant1$.
	Then, for every $\varepsilon>0$, we have
	\begin{equation*}
		\sum_{n\in J}e(f(n))
		\ll
		N^{1+\varepsilon}
		\Big(
		\lambda_k^{1/(k(k-1))}
		+N^{-1/(k(k-1))}
		+N^{-2/(k(k-1))}
		\lambda_k^{-2/(k^2(k-1))}
		\Big).
	\end{equation*}
\end{lemma}
\begin{proof}
	See Theorem 1 of Heath--Brown
	\cite{Heath-Brown-2017}.
\end{proof}

\begin{lemma}\label{ps-type-ii-split}
Let $\lambda_a$ be well--factorable of fixed order at level $D/a$, and let $|\omega_a(d)|\leqslant1$. Suppose that $MN\asymp X$, $M\geqslant N$, $1\leqslant a\leqslant D$ and $(a,l)=1$, with
\begin{equation}\label{ps-type-ii-D}
 aX^\alpha\leqslant N \ll X^{1/2} ,\qquad
 D\ll \min\bigg\{X^{(1-\alpha-\beta)/2}, \frac{X^{1-\beta}}N\bigg\},
\end{equation}
where $\alpha,\beta$ are fixed and satisfy
\begin{equation}\label{ps-type-ii-alpha-beta}
 0<\beta\leqslant\frac14,\qquad
 2(1-\gamma)<\alpha\leqslant\frac\beta2,
\end{equation}
and
\begin{equation}\label{ps-type-ii-saving}
 \gamma>1-\frac{\beta}{2([1/\beta]+1)([1/\beta]+2)}.
\end{equation}
Then, for every sufficiently small $\varepsilon>0$,
\begin{equation}\label{ps-split-bound}
 \Sigma_{II}(a,h) \ll \frac{X^{\gamma-2\varepsilon}}{a},
\end{equation}
uniformly for $j\in\{0,1\}$, for integers $h$ with $0<|h|\leqslant X^{1-\gamma+2\varepsilon}$ and for subintervals $J$ of $I$.
\end{lemma}

\begin{proof}
	We apply the well--factorability of
	$\lambda_a$ to the modulus sum in (\ref{ps-type-ii-sum}).
	For any factorisation $Q_0R_0=D/a$
	with $Q_0,R_0\geqslant1$, we set
	\begin{equation*}
		\lambda_a(d)
		=\mathop{\sum_{q\leqslant Q_0}\sum_{r\leqslant R_0}}_{qr=d}
		\lambda_{a,1}(q)\lambda_{a,2}(r),
		\qquad
		|\lambda_{a,i}(t)|\leqslant\tau_\kappa(t)
		\quad(i=1,2).
	\end{equation*}
	We divide the ranges of $q$ and $r$
	into dyadic intervals with $Q,R\geqslant1/2$ and obtain
	\begin{align}
		\Sigma_{II}(a,h)
		= & \,\, \sum_{Q\leqslant Q_0}\sum_{R\leqslant R_0}\Sigma_{II}(a,h;Q,R),
		\nonumber\\
		\Sigma_{II}(a,h;Q,R)
		= & \,\, \sum_{\substack{q\sim Q\\(q,l)=1}}\lambda_{a,1}(q)
		\sum_{\substack{r\sim R\\(r,l)=1}}\lambda_{a,2}(r)\omega_a(qr)
		\sum_{m\sim M}a_m
		\sum_{\substack{n\sim N\\mn\in J\\mn\equiv l \!\!\!\! \pmod{aqr}}}
		b_n e\big(h(mn+b+j)^\gamma\big).
		\nonumber
	\end{align}
	We take
	\begin{equation}\label{ps-split-choice}
		aQ_0=\min\{D,NX^{-\alpha}\},\qquad R_0=\frac{D}{aQ_0},
	\end{equation}
	and thus
	\begin{equation}\label{ps-split-ranges}
		\frac{aQ_0R_0^2}{M}=
		\begin{cases}
			D/M, & R_0=1,\\[2pt]
			D^2X^\alpha/(MN), & R_0>1.
		\end{cases}
	\end{equation}
	Since $MN\asymp X$, it follows from (\ref{ps-type-ii-D}) that
	\begin{equation*}
		\frac{aQ_0R_0^2}{M}
		\ll \frac{D}{M}+\frac{D^2X^\alpha}{MN}
		\ll \frac{DN}{X}+D^2X^{\alpha-1}
		\ll X^{-\beta}.
	\end{equation*}
	Hence, for each dyadic region, we have
	\begin{equation*}
		\frac{aQ}{N}\leqslant X^{-\alpha},
		\qquad
		\frac{aQR^2}{M}\ll X^{-\beta}.
	\end{equation*}
	By Cauchy's inequality, as in \S3 of Fouvry and Iwaniec \cite{Fouvry-Iwaniec-1983}, we obtain
	\begin{align}
		|\Sigma_{II}(a,h;Q,R)|^2
		\ll & \,\, QM X^{\varepsilon/4}
		\!\sum_{\substack{q\sim Q\\(q,l)=1}}\sum_{m\sim M}
		\bigg|\!\sum_{\substack{r\sim R\\(r,l)=1}}\sum_{\substack{n\sim N\\mn\in J\\mn\equiv l \!\!\!\! \pmod{aqr}}}\!
		\lambda_{a,2}(r)\omega_a(qr)b_n e\big(h(mn+b+j)^\gamma\big)\bigg|^2
		\nonumber\\
		\ll & \,\, QM X^{\varepsilon/2}
		\sum_{q\sim Q}\sum_{\substack{r_1,r_2\sim R\\(qr_1r_2,l)=1}}\sum_{n_1,n_2\sim N}
		\nonumber\\
		& \,\, \times\bigg|\sum_{\substack{m\sim M\\mn_1,mn_2\in J\\
				mn_1\equiv l \!\!\!\! \pmod{aqr_1}\\mn_2\equiv l \!\!\!\! \pmod{aqr_2}}}
		e\big(h((mn_1+b+j)^\gamma-(mn_2+b+j)^\gamma)\big)\bigg|.
		\label{ps-type-ii-cauchy}
	\end{align}
	Fix $q,r_1,r_2,n_1,n_2$ in (\ref{ps-type-ii-cauchy}) and set $d_0=(r_1,r_2)$. Since $(l,aqr_1r_2)=1$, the two congruences require $(n_i,aqr_i)=1$ for $i=1,2$.
	They are therefore equivalent to
	$m\equiv l\overline{n_i}\pmod{aqr_i}$,
	and are compatible if and only if
	\begin{equation*}
		l\overline{n_1}\equiv l\overline{n_2}
		\pmod{aqd_0}
		\quad\Longleftrightarrow\quad
		n_1\equiv n_2\pmod{aqd_0}.
	\end{equation*}
	In this case, it follows from the Chinese remainder theorem that
	there exists a unique residue class
	$m\equiv m_0\pmod{\mathfrak m}$ such that
	\begin{equation}\label{ps-type-ii-crt}
		\mathfrak m=[aqr_1,aqr_2]=aq[r_1,r_2]=\frac{aqr_1r_2}{d_0}.
	\end{equation}
	The conditions $m\sim M$ and
	$mn_1,mn_2\in J$ restrict $m$ to
	an interval, possibly empty.
	Writing $m=m_0+\mathfrak mt$,
	we obtain an interval of length $O(K)$
	in $t$, where
	\begin{equation*}
		K=\frac{M}{\mathfrak m}
		=\frac{M}{aq[r_1,r_2]}
		\gg\frac{M}{aQR^2}
		\gg X^\beta.
	\end{equation*}
	If $n_1=n_2$, the contribution of the last multiple sum in (\ref{ps-type-ii-cauchy}) satisfies
	\begin{align}
		\ll \sum_{q\sim Q}\sum_{r_1,r_2\sim R}
		\frac{MN(r_1,r_2)}{aqr_1r_2}
		= \frac{MN}{a}\sum_{q\sim Q}\frac1q
		\sum_{v\leqslant2R}\varphi(v)
		\bigg(\sum_{\substack{r\sim R\\v\mid r}}\frac1r\bigg)^2
		\ll \frac{X}{a}
		\sum_{v\leqslant2R}\frac{\varphi(v)}{v^2}
		\ll\frac{X}{a}\log(2+R).
		\label{ps-type-ii-diagonal}
	\end{align}
	If $n_1\ne n_2$, put $\Delta=|n_1-n_2|$.
	For $0<\Delta\leqslant NX^{-\alpha}$, the congruence $n_1\equiv n_2\pmod{aqd_0}$
	implies that
	\begin{equation*}
		\sum_{\substack{n_1,n_2\sim N\\
				0<|n_1-n_2|\leqslant NX^{-\alpha}\\
				n_1\equiv n_2 \!\!\!\! \pmod{aqd_0}}}1
		\ll N
		\bigg[\frac{NX^{-\alpha}}{aqd_0}\bigg]
		\ll\frac{N^2X^{-\alpha}}{aqd_0}.
	\end{equation*}
	Since $K=M/(aq[r_1,r_2])$, the contribution of these pairs
	to the last multiple  sum in (\ref{ps-type-ii-cauchy}) satisfies
	\begin{align}
		\ll \sum_{q\sim Q}\sum_{r_1,r_2\sim R}
		\frac{N^2X^{-\alpha}}{aqd_0}
		\frac{Md_0}{aqr_1r_2}
		= \frac{MN^2X^{-\alpha}}{a^2}
		\sum_{q\sim Q}\frac1{q^2}
		\sum_{r_1,r_2\sim R}\frac1{r_1r_2}
		\ll \frac{MN^2X^{-\alpha}}{a^2Q}.
		\label{ps-type-ii-small}
	\end{align}
	For $\Delta>NX^{-\alpha}$, we set
	\begin{equation*}
		G(t)=h\big(
		((m_0+\mathfrak mt)n_1+b+j)^\gamma
		-((m_0+\mathfrak mt)n_2+b+j)^\gamma
		\big).
	\end{equation*}
	For any fixed integer $k\geqslant3$ and
	$m=m_0+\mathfrak mt\sim M$, we have
	\begin{equation*}
		G^{(k)}(t)
		=h\gamma(\gamma-1)\dots(\gamma-k+1)
		\mathfrak m^k
		\big(
		n_1^k(mn_1+b+j)^{\gamma-k}
		-n_2^k(mn_2+b+j)^{\gamma-k}
		\big).
	\end{equation*}
	Moreover, for $y\asymp N$, we have
	\begin{equation*}
		\frac{\mathrm d}{\mathrm dy}
		\big(y^k(my+b+j)^{\gamma-k}\big)
		=y^{k-1}(my+b+j)^{\gamma-k-1}
		\big(\gamma my+k(b+j)\big)
		\asymp X^{\gamma-1}M^{1-k}.
	\end{equation*}
	The mean value theorem shows that $G^{(k)}(t)$ has
	constant sign and
	\begin{equation*}
		|G^{(k)}(t)|
		\asymp
		|h|\mathfrak m^k M^{\gamma-k}N^{\gamma-1}\Delta
		\asymp_{\gamma,k}TK^{-k},
		\qquad
		T=|h|X^\gamma\frac{\Delta}{N},
	\end{equation*}
	where
	\begin{equation*}
		X^{\gamma-\alpha}\ll T\ll X^{1+2\varepsilon}.
	\end{equation*}
	It follows from Lemma \ref{ps-hb-derivative} that
	\begin{align*}
		\sum_t e(G(t))
		\ll & \,\, K^{1+\varepsilon/2}
		\Big(
		(TK^{-k})^{1/(k(k-1))}
		+K^{-1/(k(k-1))}
		+T^{-2/(k^2(k-1))}
		\Big)\\
		\ll & \,\, KX^{\varepsilon/2}
		\Big(
		X^{-(k\beta-1-2\varepsilon)/(k(k-1))}
		+X^{-\beta/(k(k-1))}
		+X^{-2(\gamma-\alpha)/(k^2(k-1))}
		\Big)\\
		\ll & \,\, KX^{-2(1-\gamma+3\varepsilon)+\varepsilon/2},
	\end{align*}
	provided that
	\begin{equation*}
		2(1-\gamma)<\min\bigg\{
		\frac{k\beta-1}{k(k-1)},
		\frac{\beta}{k(k-1)},
		\frac{2(\gamma-\alpha)}{k^2(k-1)}
		\bigg\}.
	\end{equation*}
	We take $k=[1/\beta]+2$.
	It follows from (\ref{ps-type-ii-alpha-beta})
	and (\ref{ps-type-ii-saving}) that
	\begin{equation*}
		\beta<k\beta-1\leqslant2\beta,
		\qquad
		2(\gamma-\alpha)>2-2\beta
		\geqslant1+2\beta\geqslant k\beta
	\end{equation*}
	and
	\begin{equation*}
		2(1-\gamma)<\frac{\beta}{k(k-1)}.
	\end{equation*}
	For fixed $q,r_1,r_2$, we have
	\begin{equation*}
		\sum_{\substack{n_1,n_2\sim N\\n_1\ne n_2\\
		 n_1\equiv n_2 \!\!\!\! \pmod{aqd_0}}}1
		\ll N\bigg[\frac{N}{aqd_0}\bigg]
		\ll\frac{N^2}{aqd_0}.
	\end{equation*}
	Hence the contribution of $\Delta>NX^{-\alpha}$
	to the last multiple sum in (\ref{ps-type-ii-cauchy}) satisfies
	\begin{align}
		\ll	X^{-2(1-\gamma+3\varepsilon)+\varepsilon/2}
		\sum_{q\sim Q}\sum_{r_1,r_2\sim R}
		\frac{N^2}{aqd_0}
		\frac{Md_0}{aqr_1r_2}
		\ll \frac{MN^2}{a^2Q}
		X^{-2(1-\gamma+3\varepsilon)+\varepsilon/2}.
		\label{ps-type-ii-large}
	\end{align}
	
	Combining (\ref{ps-type-ii-cauchy}), (\ref{ps-type-ii-diagonal}), (\ref{ps-type-ii-small}) and (\ref{ps-type-ii-large}), we obtain
	\begin{align}
		|\Sigma_{II}(a,h;Q,R)|^2
		\ll & \,\, QM X^{\varepsilon/2}
		\bigg(\frac{X}{a}\log(2+R)+\frac{MN^2 X^{-\alpha}}{a^2Q}\bigg)
		+\frac{M^2N^2}{a^2}X^{-2(1-\gamma+3\varepsilon)+\varepsilon}
		\nonumber\\
		\ll & \,\, \frac{X^2}{a^2}
		\big(X^{\varepsilon/2-\alpha}\log(2+R)
		+X^{-2(1-\gamma+3\varepsilon)+\varepsilon}\big)
		\nonumber\\
		\ll & \,\, \frac{X^{2\gamma-5\varepsilon}}{a^2}\log(2X).
		\label{ps-type-ii-bound}
	\end{align}
	Taking square roots and summing over the $O((\log(2X))^2)$ pairs of dyadic scales gives
	\begin{equation*}
		\Sigma_{II}(a,h)
		\ll \frac{X^{\gamma-5\varepsilon/2}}{a}(\log(2X))^{5/2}
		\ll \frac{X^{\gamma-2\varepsilon}}a.
	\end{equation*}
	This completes the proof of (\ref{ps-split-bound}).
\end{proof}

\section{Estimate of Type I Sums}\label{se-type-I}

For fixed $j\in\{0,1\}$, we write the Type I
sum in (\ref{ps-vaughan-block}) as
\begin{equation}\label{ps-type-i-sum}
	\Sigma_{I}(a,h)
	=\sum_{\substack{d\leqslant D/a\\(d,l)=1}}
	\lambda_a(d)\omega_a(d)
	\sum_{m\sim M}a_m
	\sum_{\substack{n\sim N\\mn\in J\\
			mn\equiv l\!\!\!\!\pmod{ad}}}
	b_n e\big(h(mn+b+j)^\gamma\big).
\end{equation}

\begin{lemma}\label{ps-type-i}
	Suppose that $(a,l)=1$ and, for some
	fixed $0<\beta\leqslant1/30$, $\gamma>1-\beta/5$ and
	\begin{equation*}
		D\ll NX^{-1/6-\beta}.
	\end{equation*}
	Then, for $b_n=1$ or $b_n=\log n$
	and every sufficiently small $\varepsilon>0$,
	we have
	\begin{equation}\label{ps-type-i-bound}
		\Sigma_{I}(a,h)
		\ll\frac{X^{\gamma-2\varepsilon}}a,
	\end{equation}
	uniformly for $j\in\{0,1\}$,
	$0<|h|\leqslant H$ and all subintervals
	$J$ of $I$.
\end{lemma}

\begin{proof}
	For fixed $m$ and $d$, the congruence
	in (\ref{ps-type-i-sum}) requires
	$(m,ad)=1$, and hence determines a
	unique residue class
	$n\equiv n_0\pmod{ad}$.
	Writing $n=n_0+ad\,t$, the conditions
	$n\sim N$ and $mn\in J$ restrict $t$
	to an interval of length $O(K)$, where
	\begin{equation*}
		K=\frac{N}{ad}\geqslant\frac ND
		\gg X^{1/6+\beta}.
	\end{equation*}
	Since $mn\asymp X$ and
	$mad=mN/K\asymp X/K$, the sixth
	derivative has constant sign and satisfies
	\begin{align*}
		\bigg|
		\frac{\mathrm{d}^6}{\mathrm{d}t^6}
		h\big(m(n_0+ad\,t)+b+j\big)^\gamma
		\bigg|
		= & \,\, |h\gamma(\gamma-1)\dots(\gamma-5)|
		(mad)^6(mn+b+j)^{\gamma-6}\\
		\asymp & \,\, |h|X^\gamma K^{-6}.
	\end{align*}
	Applying Lemma \ref{ps-hb-derivative} with $k=6$, we obtain
	\begin{align*}
		\sum_{\substack{n\sim N\\mn\in J\\
				mn\equiv l\!\!\!\!\pmod{ad}}}
		e\big(h(mn+b+j)^\gamma\big)
		\ll & \,\,K^{1+\varepsilon/4}
		\Big(
		(|h|X^\gamma K^{-6})^{1/30}
		+K^{-1/30}
		+(|h|X^\gamma)^{-1/90}
		\Big)\\
		\ll & \,\,KX^{\varepsilon/4}
		\Big(
		X^{-(6\beta-2\varepsilon)/30}
		+X^{-(1/6+\beta)/30}
		+X^{-\gamma/90}
		\Big)\\
		\ll & \,\,KX^{-(1-\gamma+3\varepsilon)+\varepsilon/4}.
	\end{align*}
	The last estimate holds for sufficiently small $\varepsilon>0$ since
	\begin{equation*}
		1-\gamma<\frac{\beta}{5}
		\leqslant\min\bigg\{
		\frac{1/6+\beta}{30},\frac{\gamma}{90}
		\bigg\}.
	\end{equation*}
	The same bound holds for $b_n=\log n$
	after partial summation, with an
	additional factor $\log(2X)$.
	It follows from
	$K=N/(ad)\asymp X/(mad)$ that
	\begin{align*}
		\Sigma_{I}(a,h)
		\ll & \,\,
		X^{-(1-\gamma+3\varepsilon)
			+\varepsilon/2}\log(2X)
		\sum_{m\sim M}
		\sum_{d\leqslant D/a}
		\frac{X}{mad}\\
		\ll & \,\,
		\frac{X^{\gamma-5\varepsilon/2}}a
		(\log(2X))^2\\
		\ll & \,\,
		\frac{X^{\gamma-2\varepsilon}}a.
	\end{align*}
	This completes the proof of (\ref{ps-type-i-bound}).
\end{proof}

\section{Proofs of Theorems \ref{ps-standard-bv} and \ref{Theorem-1}}\label{se-bv}

In the prime case, every prime $p\in I$ exceeds
$D$ for sufficiently large $X$, so the coprimality
condition in (\ref{ps-error}) is automatic.
Thus, by the reduction in Section \ref{Preliminary}, it suffices
to establish (\ref{ps-single-frequency})
in both cases of Theorem \ref{Theorem-1}.

\subsection{The level \texorpdfstring{of distribution $1/2-\eta$}{of distribution 1/2 minus eta}}

\begin{proof}[Proof of Theorem \ref{Theorem-1}]

For Type II, we take
\begin{equation}\label{ps-general-parameters}
	\alpha=\frac{\eta}{2},\qquad \beta=\eta.
\end{equation}
In the prime case, $a\leqslant X^{1/3-\eta}$
and $N\gg X^{1/3}$, whereas $a=1$ and $N\gg X^{3/10}$
in the convolution case. In both cases, $aX^\alpha=o(N)$.
Moreover, since $M\geqslant N$,
$MN\asymp X$ and $D\leqslant X^{1/2-\eta}$,
we have
\begin{equation}\label{ps-general-lengths}
	N
	\ll X^{1/2}
	\leqslant\frac{X^{1-\beta}}D,
	\qquad
	D
	\leqslant X^{1/2-\eta}
	\leqslant X^{(1-\alpha-\beta)/2}.
\end{equation}
The assumptions on $\eta$ and $\gamma$
further give
\begin{equation}\label{ps-general-savings}
	2(1-\gamma)<\alpha=\frac\beta2,\qquad
	1-\gamma<
	\frac{\beta}{2([1/\beta]+1)([1/\beta]+2)}.
\end{equation}
Hence Lemma \ref{ps-type-ii-split} applies.
For Type I, the bound $M\ll X^{1/3}$
gives $N\gg X^{2/3}$, and consequently
\begin{equation*}
	D\ll NX^{-1/6-\eta},\qquad
	1-\gamma<\frac{\eta^3}{3}<\frac\eta5.
\end{equation*}
Thus Lemma \ref{ps-type-i} also applies
with $\beta=\eta$.

We now fix $\varepsilon>0$ sufficiently
small.
Summing over the dyadic regions, we obtain
\begin{equation*}
	T\ll\frac{X^{\gamma-2\varepsilon}}a
	(\log(2X))^C
	\ll\frac{X^{\gamma-\varepsilon}}a.
\end{equation*}
Combining (\ref{ps-single-frequency})
with (\ref{ps-fourier-truncation})
and (\ref{ps-smooth-weighted}),
we obtain (\ref{ps-local-prime-bound}),
which proves Theorem \ref{Theorem-1}.
\end{proof}

\begin{proof}[Proof of Theorem \ref{ps-standard-bv}]
 Choose $0<\eta_*<\eta$ such that
 $1-\gamma<\eta_*^3/3$, and take $\nu>0$ sufficiently small that
 \begin{equation*}
  (1-\nu)(1/2-\eta_*)>1/2-\eta.
 \end{equation*}
 Put $Y=x^{1-\nu}$ and divide $(Y,x]$ into dyadic intervals
 $I\subset(X/2,X]$, where $X\geqslant Y$. Then
 \begin{equation*}
  Q\leqslant x^{1/2-\eta}<Y^{1/2-\eta_*}
  \leqslant X^{1/2-\eta_*}.
 \end{equation*}
 Applying Theorem \ref{Theorem-1}(i) with $\eta$ replaced by
 $\eta_*$, $b=0$, $\mathcal U=\{1\}$ and $D=Q$, we choose the
 phase of $\omega_1(q)$ so that each summand equals its absolute
 value.
 Thus, for any $B>0$, we have
 \begin{equation*}
  \sum_{\substack{q\leqslant Q\\(q,l)=1}}|\lambda(q)|
  \bigg|
   \sum_{\substack{p\in I\\p\equiv l \!\!\!\! \pmod q}}
   \mathds{1}_\gamma(p)
   -\frac{1}{\varphi(q)}\sum_{p\in I}f_\gamma(p)
  \bigg|
  \ll X^\gamma(\log X)^{-B}.
 \end{equation*}
 The case $D=1$ of the same theorem gives
 \begin{equation*}
  \sum_{p\in I}\mathds{1}_\gamma(p)-\sum_{p\in I}f_\gamma(p)
  \ll X^\gamma(\log X)^{-B}.
 \end{equation*}
 Consequently, for sufficiently large $B$, we obtain
 \begin{align*}
  &\sum_{\substack{q\leqslant Q\\(q,l)=1}}
  |\lambda(q)|
  \bigg|
   \sum_{\substack{p\in I\\p\equiv l \!\!\!\! \pmod q}}\mathds{1}_\gamma(p)
   -\frac{1}{\varphi(q)}\sum_{p\in I}\mathds{1}_\gamma(p)
  \bigg|\\
  &\qquad\ll X^\gamma(\log X)^{-B}
   \bigg(1+\sum_{q\leqslant Q}\frac{\tau_\kappa(q)}{\varphi(q)}\bigg)
   \ll X^\gamma(\log x)^{-A-2}.
 \end{align*}
 Separating the possible term $p=l$ and using the divisor bounds
 for $|p-l|$ when $p\ne l$, we obtain
 \begin{align*}
  \sum_{\substack{q\leqslant Q\\(q,l)=1}}|\lambda(q)|
   \bigg|\pi_\gamma(Y;q,l)-\frac{\pi_\gamma(Y)}{\varphi(q)}\bigg|
  \ll Y^\gamma x^\varepsilon+Q(\log(2Q))^{\kappa+1}
   \ll x^\gamma(\log x)^{-A},
 \end{align*}
 where $0<\varepsilon<\nu\gamma$.
 Summing over the dyadic intervals completes the proof.
\end{proof}

\subsection{Two kinds of levels of distribution for the sieve}

\begin{proposition}\label{ps-application}
	Let $l$ be a fixed nonzero integer,
	$b\in\{-2,0,2\}$, $\kappa\in\mathbb N^+$,
	and $0.9999865<\gamma<1$.
	For any interval $I\subset[X/4,4X]$
	and every $A>0$, the following hold.
	
	\noindent\rm{(i)}
		Let $1\leqslant D\leqslant X^{0.46963}$
		and $2\leqslant z<w\leqslant X^{1/3.29}$.
		Let $\mathcal U=\{1\}$ or
		$$
		\mathcal U\subseteq
		\{p>2:z\leqslant p<w,\, p\leqslant D,\,
		(p,l)=1\}.
		$$
		For each $a\in\mathcal U$, let $\lambda_a$
		be well-factorable of level $D/a$ and
		order $\kappa$, and let $|\omega_a(d)|\leqslant1$.
		If $\mathcal U\ne\{1\}$, assume also that
		$\omega_a(d)=0$ unless $d\mid P(z)$.
		Then
		\begin{equation*}
			\sum_{a\in\mathcal U}
			\Bigg|
			\sum_{\substack{d\leqslant D/a\\(d,l)=1}}
			\lambda_a(d)\omega_a(d)
			\Bigg(
			\sum_{\substack{p\in I\\
					p\equiv l\!\!\!\!\pmod{ad}}}
			\mathds{1}_\gamma(p+b)
			-\frac1{\varphi(ad)}
			\sum_{p\in I}f_\gamma(p+b)
			\Bigg)
			\Bigg|
			\ll X^\gamma(\log X)^{-A}.
		\end{equation*}
		
	\noindent\rm{(ii)}
		Let $1\leqslant D\leqslant X^{0.4847}$, and let
		$g(k)=\sum_{mn=k}a_mb_n$ for $k\in I$,
		with $g(k)=0$ otherwise.
		Suppose that $a_m$ and $b_n$ are supported
		on dyadic intervals of scales $M$ and $N$,
		respectively, with
		\begin{equation*}
			MN\asymp X,\qquad
			X^{3/10}\ll\min(M,N)\ll X^{0.455}.
		\end{equation*}
		Assume that both coefficient sequences
		are bounded by fixed powers of $\tau_2$,
		and that at least one satisfies
		the Siegel--Walfisz condition
		(\ref{ps-sw}) at its own scale.
		Let $\lambda_1$ be a well-factorable
		weight of level $D$ and order $\kappa$,
		and let $|\omega_1(d)|\leqslant1$.
		Then we have
		\begin{equation*}
			\sum_{\substack{d\leqslant D\\(d,l)=1}}
			\lambda_1(d)\omega_1(d)
			\Bigg(
			\sum_{\substack{k\in I\\
					k\equiv l\!\!\!\!\pmod d}}
			g(k)\mathds{1}_\gamma(k+b)
			-\frac1{\varphi(d)}
			\sum_{\substack{k\in I\\(k,d)=1}}
			g(k)f_\gamma(k+b)
			\Bigg)
			\ll X^\gamma(\log X)^{-A}.
		\end{equation*}
\end{proposition}

\begin{proof}
	For Type II, we take
	\begin{equation}\label{ps-numeric-parameters}
		\alpha=4\times 10^{-5},\qquad
		\beta=0.03037.
	\end{equation}
	In the prime case, (\ref{ps-vaughan-ranges})
	and the conditions on $\mathcal U$ give
	\begin{equation*}
		a\leqslant X^{1/3.29},\qquad
		N\gg X^{1/3},\qquad M\gg X^{1/2}.
	\end{equation*}
	For the convolution, we take $a=1$
	and, interchanging the factors if necessary,
	assume $M\geqslant N$. Then
	\begin{equation*}
		X^{3/10}\ll N\ll X^{0.455},
		\qquad M\gg X^{0.545}.
	\end{equation*}
	Thus $aX^\alpha\leqslant N$ in both cases,
	and
	\begin{align*}
		\frac DM
		&\ll X^{0.46963-1/2}=X^{-\beta}
		\qquad\text{(prime case)},\\
		\frac DM
		&\ll X^{0.48470-0.545}
		=X^{-0.06030}\ll X^{-\beta}
		\qquad\text{(convolution case)}.
	\end{align*}
	Since $MN\asymp X$ and $M\geqslant N$,
	we also have
	\begin{equation*}
		N\ll X^{1/2},\qquad
		N\ll\frac{X^{1-\beta}}D,\qquad
		D\leqslant X^{0.48470}
		<X^{(1-\alpha-\beta)/2}
		=X^{0.484795}.
	\end{equation*}
	Moreover, $[1/\beta]=32$ and
	$\gamma>0.9999865$ give
	\begin{equation*}
		2(1-\gamma)<\alpha\leqslant\frac\beta2,
		\qquad
		1-\gamma<0.0000135
		<\frac{\beta}{2\cdot33\cdot34}.
	\end{equation*}
	Hence Lemma \ref{ps-type-ii-split} applies.
	For Type I, the bound $M\ll X^{1/3}$
	gives $N\gg X^{2/3}$. Since
	$D\leqslant X^{0.46963}$, we have
	\begin{equation*}
		D\ll NX^{-1/6-\beta},\qquad
		1-\gamma<\frac\beta5.
	\end{equation*}
	Thus Lemma \ref{ps-type-i} also applies.
	
	We now fix $\varepsilon>0$ sufficiently
	small.	Applying Lemma \ref{ps-type-ii-split}
	and Lemma \ref{ps-type-i} and summing over
	the dyadic ranges, we obtain
	\begin{equation*}
		T\ll\frac{X^{\gamma-2\varepsilon}}a
		(\log(2X))^C
		\ll\frac{X^{\gamma-\varepsilon}}a.
	\end{equation*}
	Combining (\ref{ps-single-frequency})
	with the reduction in Section
	\ref{Preliminary} and
	(\ref{ps-smooth-weighted})
	completes the proof.
\end{proof}

\section{Chen's weighted sieve}\label{Chen-Sieve}

Fix $0.9999865<\gamma<1$. To prove Theorems \ref{Theorem-2} and \ref{Theorem-3}, it suffices, for each $b\in\{0,2\}$,
to establish a lower bound of order
$X^\gamma/(\log X)^2$ for the number of primes
$p$ satisfying
\begin{equation}
X/2<p\leqslant X,\qquad
\mathds{1}_\gamma(p+b)=1,\qquad
\Omega(p+2)\leqslant2.
\end{equation}
For this purpose, we apply Chen's weighted sieve
\cite{Chen-1973}, using the two levels of distribution
established in Proposition \ref{ps-application}. We choose
\begin{equation}
	u=10.92,\qquad v=3.29,\qquad \xi_1=0.46963,\qquad \xi_2=0.4847.
\end{equation}

\subsection{Some Preliminary Lemmas} \label{sbse-6.1}

Let $\mathscr{P}$ be the set of odd primes.
For a finite sequence $\mathscr{C}$ of positive integers, counted
with multiplicity, let $\mathscr{C}_d$ denote the subsequence of
elements divisible by $d$. We set
\begin{equation*}
	S(\mathscr{C},\mathscr{P},t)
	=\sum_{\substack{n\in\mathscr{C}\\(n,P(t))=1}}1.
\end{equation*}
For some $\mathcal X\geqslant0$, write
\begin{equation*}
	|\mathscr{C}_d|
	=\frac{\mathcal X}{\varphi(d)}+r(d)
	\quad(d\mid P(t)).
\end{equation*}
The associated local sieve density is $1/(p-1)$ at each odd prime $p$. By Mertens' formula, we have
\begin{align}
	V(t)
	= & \,\, \prod_{2<p<t}\bigg(1-\frac{1}{p-1}\bigg)
	\nonumber\\
	= & \,\, 2\prod_{p<t}\bigg(1-\frac1p\bigg)
	\prod_{2<p<t}\bigg(1-\frac1{(p-1)^2}\bigg)
	\nonumber\\
	= & \,\, \frac{2\mathfrak{S}e^{-C_0}}{\log t}
	\bigg(1+O\bigg(\frac1{\log t}\bigg)\bigg),
	\label{V(z)-def}
\end{align}
where $C_0$ is Euler's constant and
\begin{equation*}
	\mathfrak{S}
	=\prod_{p>2}\bigg(1-\frac1{(p-1)^2}\bigg).
\end{equation*}
In particular, for $2\leqslant t_1\leqslant t_2$, we have
\begin{equation}\label{sieve-condi-2}
	\prod_{\substack{t_1\leqslant p<t_2\\p\in\mathscr{P}}}
	\bigg(1-\frac1{p-1}\bigg)^{-1}
	=\frac{V(t_1)}{V(t_2)}
	=\frac{\log t_2}{\log t_1}
	\bigg(1+O\bigg(\frac1{\log t_1}\bigg)\bigg).
\end{equation}

We shall use the following form of the linear sieve with well--factorable remainders.

\begin{lemma}\label{lemma-well-factorable-sieve}
	Let $\varepsilon_s>0$ be sufficiently small, and let $D>1$ be
	sufficiently large. Suppose that
	\begin{equation*}
		s=\frac{\log D}{\log t}\geqslant 1.
	\end{equation*}
	Then we have
	\begin{align}
		S(\mathscr C,\mathscr P,t)
		&\geqslant \mathcal XV(t)
		\big(f(s)-O(\varepsilon_s)\big)
		-\sum_{d\mid P(t)}
		\widetilde{\lambda}^{-}(d)r(d)
		-O_{\varepsilon_s}(|r(1)|\log(2D)),
		\label{lower-sieve}\\
		S(\mathscr C,\mathscr P,t)
		&\leqslant \mathcal XV(t)
		\big(F(s)+O(\varepsilon_s)\big)
		+\sum_{d\mid P(t)}
		\widetilde{\lambda}^{+}(d)r(d)
		+O_{\varepsilon_s}(|r(1)|\log(2D)).
		\label{upper-sieve}
	\end{align}
	where
	\begin{equation*}
		\widetilde{\lambda}^{\pm}(d)
		=\sum_{j\leqslant\exp(\varepsilon_s^{-3})}
		\lambda_j^\pm(d),
	\end{equation*}
	and each $\lambda_j^\pm$ is a well-factorable
	weight of level $D$ with $1$-bounded factors. The functions $f(s)$ and $F(s)$ are determined by
	\begin{equation}\label{diff-eq}
		\begin{cases}
			sF(s)=2e^{C_0}, & 0<s\leqslant3,\\
			sf(s)=0, & 0<s\leqslant2,\\
			\displaystyle\frac{\mathrm{d}}{\mathrm{d}s}(sF(s))
			=f(s-1), & s>3,\\[6pt]
			\displaystyle\frac{\mathrm{d}}{\mathrm{d}s}(sf(s))
			=F(s-1), & s>2.
		\end{cases}
	\end{equation}
\end{lemma}

\begin{proof}
	The sieve dimension condition follows from
	(\ref{sieve-condi-2}). Put
	\begin{equation*}
		r_{\mathscr C}(d)=|\mathscr C_d|-
		\frac{|\mathscr C|}{\varphi(d)}.
	\end{equation*}
	Since $|\mathscr C|=\mathcal X+r(1)$, we have
	\begin{equation}\label{ps-sieve-centre}
		r_{\mathscr C}(d)=r(d)-\frac{r(1)}{\varphi(d)}.
	\end{equation}
	Since $\widetilde{\lambda}^{\pm}$ is a sum of at most
	$\exp(\varepsilon_s^{-3})$ well--factorable weights
	with $1$-bounded factors, we have
	\begin{equation*}
		\sum_{d\mid P(t)}
		\frac{|\widetilde{\lambda}^{\pm}(d)|}{\varphi(d)}
		\ll_{\varepsilon_s} \sum_{d\leqslant D}\frac1{\varphi(d)}
		\ll\log(2D).
	\end{equation*}
	Since $V(t)\leqslant1$ and $f(s),F(s)\ll1$ for $s\geqslant1$,
	(\ref{lower-sieve}) and (\ref{upper-sieve}) follow from
	(\ref{ps-sieve-centre}) and Theorem 2.10 of Lichtman \cite{Lichtman-2025}.
\end{proof}

\begin{lemma}\label{lemma-linear-sieve-function}
Let $F(s)$ and $f(s)$ be defined as in (\ref{diff-eq}). Then we have
\begin{align*}
F(s) = & \,\, \frac{2e^{C_0}}{s},
				\qquad 0<s\leqslant3;
                \nonumber \\
F(s) = & \,\, \frac{2e^{C_0}}{s}\bigg(1+\int_{2}^{s-1}\frac{\log(t-1)}{t}\mathrm{d}t\bigg),
				\qquad 3\leqslant s\leqslant5;
                \nonumber \\
f(s) = & \,\, \frac{2e^{C_0}\log(s-1)}{s},
				\qquad 2\leqslant s\leqslant4;
                \nonumber \\
f(s) = & \,\, \frac{2e^{C_0}}{s}\bigg(\log(s-1)
				+\int_3^{s-1}\frac{\mathrm{d}t_1}{t_1}\int_{2}^{t_1-1}
            	\frac{\log(t_2-1)}{t_2}\mathrm{d}t_2\bigg),
	            \qquad 4\leqslant s\leqslant6;
\end{align*}
where $C_0$ denotes Euler's constant.
\end{lemma}
\begin{proof}
See (7.51)--(7.54) on page 127 of Chapter VII in Pan and Pan \cite{Pan-Pan-book}.
\end{proof}

\subsection{Weighted Sieve Method}

Fix $b\in\{0,2\}$ and set
\begin{equation*}
	\mathscr A
	=\big\{p+2:X/2<p\leqslant X,\
	\mathds{1}_\gamma(p+b)=1\big\}.
\end{equation*}
For integers $a$ with $X/2+2<a\leqslant X+2$, we set
\begin{align*}
	\varrho_1(a)
	= & \,\, \sum_{\substack{X^{1/u}\leqslant p<X^{1/v}\\p\mid a}}1,\\
	\varrho_2(a)
	= & \,\, \begin{cases}
		1, & \textrm{if } a=p_1p_2p_3,\
		X^{1/u}\leqslant p_1<X^{1/v}\leqslant p_2<p_3,\\
		0, & \textrm{otherwise},
	\end{cases}\\
	\varrho_3(a)
	= & \,\, \begin{cases}
		1, & \textrm{if } a=p_1p_2p_3,\
		X^{1/v}\leqslant p_1<p_2<p_3,\\
		0, & \textrm{otherwise}.
	\end{cases}
\end{align*}
For every squarefree integer $a\in\mathscr A$
satisfying $(a,P(X^{1/u}))=1$, we claim that
\begin{equation}\label{weight-ineq}
	\mathds{1}_{\mathcal P_2}(a)
	\geqslant
	1-\frac12\varrho_1(a)
	-\frac12\varrho_2(a)-\varrho_3(a).
\end{equation}
If $\Omega(a)\leqslant2$, the inequality is immediate.
Suppose that $\Omega(a)\geqslant3$.
If $\varrho_1(a)\geqslant2$, the right-hand side
of (\ref{weight-ineq}) is nonpositive.
If $\varrho_1(a)=1$ and $\Omega(a)\geqslant4$, then
\begin{equation*}
	a\geqslant X^{1/u+3/v}>X^{1.003}>X+2,
\end{equation*}
which is impossible. Hence $\Omega(a)=3$ and
$\varrho_2(a)=1$, so the right-hand side
of (\ref{weight-ineq}) is zero.
If $\varrho_1(a)=0$, then all prime factors
of $a$ are no less than $X^{1/v}$. Since
\begin{equation*}
	X^{4/v}>X^{1.2}>X+2,
\end{equation*}
we must have $\Omega(a)=3$ and
$\varrho_3(a)=1$. This proves (\ref{weight-ineq}).

Put
\begin{equation*}
	S=S(\mathscr A,\mathscr P,X^{1/u}),\qquad
	S_i=\sum_{\substack{a\in\mathscr A\\(a,P(X^{1/u}))=1}}
	\varrho_i(a)\quad(i=1,2,3).
\end{equation*}
Since every $a\in\mathscr A$ is odd for
sufficiently large $X$, we have
\begin{align*}
	\sum_{\substack{a\in\mathscr A\\
			(a,P(X^{1/u}))=1\\\mu^2(a)=0}}1
	\leqslant & \,\,
	\sum_{X^{1/u}\leqslant p\leqslant(X+2)^{1/2}}
	\sum_{\substack{a\leqslant X+2\\p^2\mid a}}1
	\leqslant
	(X+2)\sum_{p\geqslant X^{1/u}}\frac1{p^2}
	\ll X^{1-1/u}.
\end{align*}
Combining this with (\ref{weight-ineq}), we obtain
\begin{align}
	\big|\big\{a\in\mathscr A:
	a=\mathcal P_2\big\}\big|
	\geqslant&\,\,
	\sum_{\substack{a\in\mathscr A\\
			(a,P(X^{1/u}))=1\\\mu^2(a)=1}}
	\bigg(1-\frac12\varrho_1(a)
	-\frac12\varrho_2(a)-\varrho_3(a)\bigg)
	\nonumber\\
	\geqslant&\,\,
	S-\frac12S_1-\frac12S_2-S_3
	-O(X^{1-1/u}).
	\label{lower-tran-2}
\end{align}

\subsubsection{Lower Bound Estimate for $S$}

For $d|P(X^{1/u})$,
the condition $d| p+2$ is equivalent to
$p\equiv-2\pmod d$. Hence, by the definition of
$\mathscr A$, we have
\begin{align*}
	|\mathscr A_d|
	=&\,\, \sum_{\substack{X/2<p\leqslant X\\
			p\equiv-2 \!\!\!\! \pmod d}}
	\mathds{1}_\gamma(p+b)\\
	=&\,\, \frac{1}{\varphi(d)}
	\sum_{X/2<p\leqslant X}f_\gamma(p+b)\\
	&\,\,+
	\bigg(\sum_{\substack{X/2<p\leqslant X\\
			p\equiv-2 \!\!\!\! \pmod d}}
	\mathds{1}_\gamma(p+b)
	-\frac{1}{\varphi(d)}
	\sum_{X/2<p\leqslant X}f_\gamma(p+b)
	\bigg)\\
	=: &\,\, \frac{\mathcal X}{\varphi(d)}+r(d).
\end{align*}
In Proposition \ref{ps-application}(i), take
$\mathcal U=\{1\}$, $l=-2$, $D=X^{\xi_1}$ and
$\omega_1(d)=\mathds{1}_{\{d\mid P(X^{1/u})\}}$.
Since $p>X/2>X^{\xi_1}$, the coprimality condition
in the smooth comparison term is automatic.
Consequently, for each component $\lambda_j^-$
of the lower bound sieve, we obtain
\begin{align}
	&
	\sum_{d\mid P(X^{1/u})}\lambda_j^-(d)r(d)
	\nonumber\\
	&=
	\sum_{\substack{d\leqslant X^{\xi_1}\\
			(d,2)=1}}
	\lambda_j^-(d)\omega_1(d)
	\bigg(
	\sum_{\substack{X/2<p\leqslant X\\
			p\equiv-2 \!\!\!\! \pmod d}}
	\mathds{1}_\gamma(p+b)
	-\frac{1}{\varphi(d)}
	\sum_{X/2<p\leqslant X}f_\gamma(p+b)
	\bigg)
	\nonumber\\
	&\ll X^\gamma(\log X)^{-A}.
	\label{ps-S-error}
\end{align}
Summing over $j$ in (\ref{ps-S-error}) gives
\begin{equation*}
	\sum_{d\mid P(X^{1/u})}\widetilde\lambda^-(d)r(d)
	\ll X^\gamma(\log X)^{-A}.
\end{equation*}
Applying the same proposition with the weight supported at $d=1$, we obtain
\begin{equation*}
	r(1)
	=\sum_{X/2<p\leqslant X}
	\mathds{1}_\gamma(p+b)-\mathcal X
	\ll X^\gamma(\log X)^{-A}.
\end{equation*}

For the smooth main term $\mathcal X$, the prime
number theorem and partial summation give
\begin{align}
	\mathcal X
	= & \,\, \gamma\sum_{X/2<p\leqslant X}p^{\gamma-1}
	+O(X^{\gamma-1})
	\nonumber\\
	= & \,\, \int_{X/2}^X
	\frac{\gamma t^{\gamma-1}}{\log t}\mathrm{d}t
	+O\big(X^\gamma(\log X)^{-2}\big)
	\nonumber\\
	= & \,\, \frac{(1-2^{-\gamma})X^\gamma}{\log X}
	\big(1+O((\log X)^{-1})\big).
	\label{ps-forward-mass}
\end{align}
Taking $A\geqslant5$ and applying Lemma
\ref{lemma-well-factorable-sieve} with $t=X^{1/u}$ and $D=X^{\xi_1}$,
we obtain
\begin{equation*}
	S\geqslant \mathcal X V(X^{1/u})\big(f(u\xi_1)-O(\varepsilon_s)\big)
	-O\big(X^\gamma(\log X)^{-3}\big).
\end{equation*}
Since $4<u\xi_1=5.1283596<6$, it follows from Lemma
\ref{lemma-linear-sieve-function} and (\ref{V(z)-def}) that
\begin{align}
	S
	\geqslant
	\frac{4\mathfrak S\mathcal X}
	{\xi_1\log X}
	\bigg(
	\log(u\xi_1-1)
	+\int_3^{u\xi_1-1}\frac{\mathrm dt_1}{t_1}
	\int_2^{t_1-1}
	\frac{\log(t_2-1)}{t_2}\,\mathrm dt_2
	-O(\varepsilon_s)
	\bigg)
	-
	O\big(X^\gamma(\log X)^{-3}\big).
	\label{S-lower-final}
\end{align}

\subsubsection{Upper Bound Estimate for $S_1$}

By the definition of $S_1$, we have
\begin{align}\label{S_1-upper-1}
	S_1
	= & \,\, \sum_{\substack{a\in\mathscr A\\(a,P(X^{1/u}))=1}}
	\sum_{\substack{X^{1/u}\leqslant p_1<X^{1/v}\\p_1\mid a}}1
	= \sum_{X^{1/u}\leqslant p_1<X^{1/v}}
	\sum_{\substack{a\in\mathscr A\\
			a\equiv 0 \!\!\!\! \pmod{p_1}\\
			(a,P(X^{1/u}))=1}}1
	\nonumber\\
	= & \,\, \sum_{X^{1/u}\leqslant p_1<X^{1/v}}
	S(\mathscr A_{p_1},\mathscr P,X^{1/u}).
\end{align}
For $X^{1/u}\leqslant p_1<X^{1/v}$ and $d\mid P(X^{1/u})$, we have
$(p_1,d)=1$ and
$\varphi(p_1d)=(p_1-1)\varphi(d)$. Hence we get
\begin{align*}
	|(\mathscr A_{p_1})_d|
	=&\,\, |\mathscr A_{p_1d}|
	=\sum_{\substack{X/2<p\leqslant X\\
			p\equiv-2\!\!\!\!\pmod{p_1d}}}
	\mathds{1}_\gamma(p+b)\\
	=&\,\,\frac{\mathcal X}{(p_1-1)\varphi(d)}
	+\bigg(
	\sum_{\substack{X/2<p\leqslant X\\
			p\equiv-2\!\!\!\!\pmod{p_1d}}}
	\mathds{1}_\gamma(p+b)
	-\frac{1}{\varphi(p_1d)}
	\sum_{X/2<p\leqslant X}f_\gamma(p+b)
	\bigg).
\end{align*}
Let $\lambda_{p_1,j}^+$ denote the $j$-th well-factorable component
of the upper bound sieve for $\mathscr A_{p_1}$
at level $X^{\xi_1}/p_1$.
For each fixed $j$, Proposition \ref{ps-application}(i) with
$l=-2$, $D=X^{\xi_1}$, $(z,w)=(X^{1/u},X^{1/v})$,
$\mathcal U=\{p_1:X^{1/u}\leqslant p_1<X^{1/v}\}$ and
$\omega_{p_1}(d)=\mathds{1}_{\{d\mid P(X^{1/u})\}}$ gives
\begin{equation}\label{S_1-error-total}
	\sum_{X^{1/u}\leqslant p_1<X^{1/v}}
	\bigg|\sum_{d\mid P(X^{1/u})}\lambda_{p_1,j}^+(d)
	\bigg(|\mathscr A_{p_1d}|-\frac{\mathcal X}{(p_1-1)\varphi(d)}
	\bigg)\bigg|\ll X^\gamma(\log X)^{-A}.
\end{equation}
Taking weights supported at $d=1$, we also obtain
\begin{equation*}
	\sum_{X^{1/u}\leqslant p_1<X^{1/v}}
	\bigg|
	|\mathscr A_{p_1}|
	-\frac{\mathcal X}{p_1-1}
	\bigg|
	\ll X^\gamma(\log X)^{-A}.
\end{equation*}
For $X^{1/u}\leqslant p_1<X^{1/v}$, the sieve parameter satisfies
\begin{equation*}
	1.8<u(\xi_1-1/v)
	\leqslant u\bigg(\xi_1-\frac{\log p_1}{\log X}\bigg)
	\leqslant u\xi_1-1<4.13.
\end{equation*}
Applying Lemma \ref{lemma-well-factorable-sieve} to
$\mathscr A_{p_1}$ with main term $\mathcal X/(p_1-1)$,
$t=X^{1/u}$ and $D=X^{\xi_1}/p_1$, for $A\geqslant5$, we deduce from
(\ref{S_1-error-total}) and the preceding estimate that
\begin{align*}
	S_1
	\leqslant \mathcal X V(X^{1/u})
	\sum_{X^{1/u}\leqslant p_1<X^{1/v}}
	\frac{
		F\big(u(\xi_1-\log p_1/\log X)\big)
		+O(\varepsilon_s)}
	{p_1-1}+O\big(X^\gamma(\log X)^{-3}\big).
\end{align*}
It follows from Mertens' formula and partial summation that
\begin{align}
	\sum_{X^{1/u}\leqslant p_1<X^{1/v}}
	\frac{
		F\big(u(\xi_1-\log p_1/\log X)\big)}
	{p_1-1}
	= & \,\,\int_{1/u}^{1/v}
	F\big(u(\xi_1-t)\big)
	\frac{\mathrm{d}t}{t}
	+O\big((\log X)^{-1}\big).
	\label{ps-S1-integral}
\end{align}
Since $1/u<\xi_1-3/u<1/v$, splitting the integral in
(\ref{ps-S1-integral}) at $t=\xi_1-3/u$ and applying
Lemma \ref{lemma-linear-sieve-function} together with
(\ref{V(z)-def}), we obtain
\begin{align}
	S_1
	\leqslant & \,\, \frac{4\mathfrak S\mathcal X}
	{\log X}
	\bigg(\int_{\xi_1-3/u}^{1/v}
	\frac{\mathrm{d}t}{t(\xi_1-t)}
	+\int_{1/u}^{\xi_1-3/u}
	\frac{1}{t(\xi_1-t)}
	\bigg(1+\int_2^{u(\xi_1-t)-1}
	\frac{\log(r-1)}{r}\,
	\mathrm{d}r\bigg)\mathrm{d}t +O(\varepsilon_s)\bigg)
	\nonumber\\
	& \,\,
	+O\big(X^\gamma(\log X)^{-3}\big).
	\label{S_1-upper-final}
\end{align}

\subsubsection{Upper Bound Estimate for $S_2$}\label{ps-switching}

By the definition of $\varrho_2(a)$, we have
\begin{align*}
	S_2
	= & \,\, \sum_{\substack{a\in\mathscr A\\(a,P(X^{1/u}))=1}}
	\sum_{\substack{a=p_1p_2p_3\\
			X^{1/u}\leqslant p_1<X^{1/v}\leqslant p_2<p_3}}1
	\\
	= & \,\, \sum_{X^{1/u}\leqslant p_1<X^{1/v}}
	\sum_{X^{1/v}\leqslant p_2<((X+2)/p_1)^{1/2}}
	\sum_{\substack{p_2<p_3\leqslant(X+2)/(p_1p_2)\\
			p_1p_2p_3>X/2+2\\p_1p_2p_3-2\in\mathscr P}}
	\mathds{1}_\gamma(p_1p_2p_3+b-2).
\end{align*}
Define
\begin{align*}
	\mathscr C
	=  \big\{n=p_1p_2p_3-2:
	X^{1/u}\leqslant p_1<X^{1/v}\leqslant p_2<p_3,\,
	X/2<n\leqslant X,\,
	\mathds{1}_\gamma(n+b)=1\big\}.
\end{align*}
Since $p_1<p_2<p_3$, each element of
$\mathscr C$ has a unique representation of
the prescribed form. Put $y=X^{\xi_2/3}$.
Moreover, every prime $n\in\mathscr C$ satisfies
\begin{equation*}
	n>X/2>y,
\end{equation*}
and hence $(n,P(y))=1$. Therefore, we have
\begin{align*}
	S_2 = \sum_{\substack{n\in\mathscr C\\n\in\mathscr P}}1
	\leqslant  \sum_{\substack{n\in\mathscr C\\(n,P(y))=1}}1
	= S(\mathscr C,\mathscr P,y).
\end{align*}
To apply Proposition \ref{ps-application} (ii),
we cover the prime triples $(p_1,p_2,p_3)$
by cubes of the form
\begin{equation*}
	\mathcal B=
	[\Delta^{\ell_1},\Delta^{\ell_1+1})
	\times[\Delta^{\ell_2},\Delta^{\ell_2+1})
	\times[\Delta^{\ell_3},\Delta^{\ell_3+1}),
\end{equation*}
where $\ell_1,\ell_2,\ell_3\in\mathbb Z$ and
$\Delta=\exp((\log X)^{-2})$.
Let $\mathcal B_2$ denote the collection of
such regions intersecting
\begin{equation*}
	X^{1/u}\leqslant t_1<X^{1/v}\leqslant t_2<t_3,
	\qquad
	X/2+2<t_1t_2t_3\leqslant X+2,
\end{equation*}
and thus
\begin{equation*}
	\#\mathcal B_2
	\ll\bigg(\frac{\log X}{\log\Delta}\bigg)^3
	\ll(\log X)^9.
\end{equation*}
For each $\mathcal B=I_1\times I_2\times I_3
\in\mathcal B_2$, we set
\begin{equation*}
	\mathscr C_{\mathcal B}
	=\big\{p_1p_2p_3-2:
	p_j\in I_j\ (1\leqslant j\leqslant3),\,
	\mathds{1}_\gamma(p_1p_2p_3+b-2)=1\big\},
\end{equation*}
where each prime triple is counted with multiplicity.
Since every prime triple defining $\mathscr C$ lies in exactly one such region, we obtain
\begin{align}
	S_2
	\leqslant & \,\, S(\mathscr C,\mathscr P,y)
	\nonumber\\
	= & \,\, \sum_{\mathcal B\in\mathcal B_2}
	\sum_{\substack{
			p_j\in I_j\ (1\leqslant j\leqslant3)\\
			X^{1/u}\leqslant p_1<X^{1/v}\leqslant p_2<p_3\\
			X/2+2<p_1p_2p_3\leqslant X+2\\
			(p_1p_2p_3-2,P(y))=1}}
	\mathds{1}_\gamma(p_1p_2p_3+b-2)
	\nonumber\\
	\leqslant & \,\, \sum_{\mathcal B\in\mathcal B_2}
	\sum_{\substack{
			p_j\in I_j\ (1\leqslant j\leqslant3)\\
			(p_1p_2p_3-2,P(y))=1}}
	\mathds{1}_\gamma(p_1p_2p_3+b-2)
	\nonumber\\
	= & \,\, \sum_{\mathcal B\in\mathcal B_2}
	S(\mathscr C_{\mathcal B},\mathscr P,y).
	\label{ps-switched-majorant}
\end{align}

Fix
$\mathcal B=I_1\times I_2\times I_3\in\mathcal B_2$.
Since $\mathcal B$ meets the original region,
there exist $t_j\in I_j$ satisfying
\begin{equation*}
	X^{1/u}\leqslant t_1<X^{1/v}\leqslant t_2<t_3,
	\qquad
	X/2+2<t_1t_2t_3\leqslant X+2.
\end{equation*}
In particular,
\begin{equation*}
	X^{1/u} t_2^2\leqslant t_1t_2^2
	<t_1t_2t_3\leqslant X+2,
	\qquad
	X^{1/v}\leqslant t_2<
	\bigg(\frac{X+2}{X^{1/u}}\bigg)^{1/2}.
\end{equation*}
Taking $m=p_1p_3$ and $n=p_2$, with
$M=\Delta^{\ell_1+\ell_3}$ and
$N=\Delta^{\ell_2}$, we obtain
\begin{equation*}
	MN\asymp X,\qquad
	X^{1/v}\ll N\ll X^{(1-1/u)/2},
\end{equation*}
and thus
\begin{equation*}
	X^{3/10}\ll\min(M,N)=N\ll X^{0.455}.
\end{equation*}
We set
\begin{equation*}
	\alpha(m)
	=\sum_{\substack{p_1\in I_1\\p_3\in I_3\\
			p_1p_3=m}}1,\qquad
	\beta(n)=\sum_{\substack{p_2\in I_2\\p_2=n}}1,
	\qquad
	g(k)=\sum_{mn=k}\alpha(m)\beta(n).
\end{equation*}
Clearly,
\begin{equation*}
	0\leqslant\alpha(m)\leqslant\tau_2(m),
	\qquad
	0\leqslant\beta(n)\leqslant1.
\end{equation*}
Moreover, $\alpha(m)\beta(n)=0$ unless
\begin{equation*}
	M\leqslant m<\Delta^2M,\qquad
	N\leqslant n<\Delta N.
\end{equation*}
Thus $g(k)=0$ unless
\begin{equation*}
	k\in I:=[MN,\Delta^3MN)\subset[X/4,4X].
\end{equation*}
By the definition of $g$, for $d\mid P(y)$,
we have
\begin{align*}
	|(\mathscr C_{\mathcal B})_d|
	=&\,\,\sum_{\substack{p_j\in I_j\ (1\leqslant j\leqslant3)\\
			d\mid p_1p_2p_3-2}}
	\mathds{1}_\gamma(p_1p_2p_3+b-2)
	=\sum_{\substack{p_j\in I_j\ (1\leqslant j\leqslant3)\\
			p_1p_2p_3\equiv2\!\!\!\!\pmod d}}
	\mathds{1}_\gamma(p_1p_2p_3+b-2)\\
	=&\,\,\sum_{\substack{k\in I\\
			k\equiv2\!\!\!\!\pmod d}}
	g(k)\mathds{1}_\gamma(k+b-2).
\end{align*}
For the smooth main term, we set
\begin{equation*}
	\mathcal X_{\mathcal B}
	=  \sum_{\substack{p_j\in I_j\\
			1\leqslant j\leqslant3}}
	f_\gamma(p_1p_2p_3+b-2)
	=  \sum_{k\in I}g(k)f_\gamma(k+b-2).
\end{equation*}
It remains to verify (\ref{ps-sw}) for $\beta$.
For $q\leqslant(\log X)^B$, uniformly for
subintervals $J$ of $I_2$,
it follows from the Siegel--Walfisz
theorem that
\begin{align*}
	&\,\, \sum_{\substack{n\in J\\
			n\equiv s \!\!\!\! \pmod q\\
			(n,r)=1}}\beta(n)
	-\frac1{\varphi(q)}
	\sum_{\substack{n\in J\\(n,qr)=1}}\beta(n)\\
	=&\,\,\bigg(\sum_{\substack{p\in J\\
			p\equiv s \!\!\!\! \pmod q}}1
	-\frac1{\varphi(q)}\sum_{p\in J}1\bigg)
	-\bigg(\sum_{\substack{p\in J\\
			p\equiv s \!\!\!\! \pmod q\\
			p\mid r}}1
	-\frac1{\varphi(q)}
	\sum_{\substack{p\in J\\p\mid qr}}1\bigg)\\
	\ll &\,\, N(\log X)^{-A}+\tau_2(qr).
\end{align*}
For $q>(\log X)^B$, the left-hand side
of (\ref{ps-sw}) is bounded by
\begin{align*}
	\frac Nq+1+\frac N{\varphi(q)}
	\ll N(\log X)^{-B}
	+1+N(\log X)^{-B/2}
	\ll N(\log X)^{-A},
\end{align*}
provided that $B>2A$.
Since $N\gg X^{3/10}$, these estimates imply
(\ref{ps-sw}) with $C=1$ uniformly in $\mathcal B$.
For each well-factorable component $\lambda_j^+$
of the upper bound sieve at level $X^{\xi_2}$,
Proposition \ref{ps-application}(ii), with
$l=2$, $b$ replaced by $b-2$ and
$\omega_1(d)=\mathds{1}_{\{d\mid P(y)\}}$,
gives
\begin{equation*}
	\sum_{d\mid P(y)}\lambda_j^+(d)
	\bigg(
	\sum_{\substack{k\in I\\k\equiv2\!\!\!\!\pmod d}}
	g(k)\mathds{1}_\gamma(k+b-2)
	-\frac1{\varphi(d)}
	\sum_{\substack{k\in I\\(k,d)=1}}g(k)f_\gamma(k+b-2)
	\bigg)
	\ll X^\gamma(\log X)^{-A}.
\end{equation*}
By the definition of $\mathcal X_{\mathcal B}$,
we obtain
\begin{align*}
	|(\mathscr C_{\mathcal B})_d|
	-\frac{\mathcal X_{\mathcal B}}{\varphi(d)}
	= & \,\,
	\bigg(
	\sum_{\substack{k\in I\\k\equiv2\!\!\!\!\pmod d}}
	g(k)\mathds{1}_\gamma(k+b-2)
	-\frac1{\varphi(d)}
	\sum_{\substack{k\in I\\(k,d)=1}}g(k)f_\gamma(k+b-2)
	\bigg)
	\\
	& \,\,-\frac1{\varphi(d)}
	\sum_{\substack{k\in I\\(k,d)>1}}g(k)f_\gamma(k+b-2).
\end{align*}
For $p_j\in I_j$, we have
\begin{equation*}
	\sum_{\substack{d\leqslant X^{\xi_2}\\p_j\mid d}}
	\frac1{\varphi(d)}
	\leqslant\frac1{p_j-1}
	\sum_{e\leqslant X^{\xi_2}/p_j}\frac1{\varphi(e)}
	\ll\frac{\log X}{p_j}.
\end{equation*}
Since $p_j\gg X^{1/u}$ and $g(k)\leqslant\tau_3(k)$, it follows that
\begin{align*}
	\sum_{d\leqslant X^{\xi_2}}\frac1{\varphi(d)}
	\sum_{\substack{k\in I\\(k,d)>1}}g(k)f_\gamma(k+b-2)
	\leqslant & \,\,
	\sum_{\substack{p_j\in I_j\\1\leqslant j\leqslant3}}
	f_\gamma(p_1p_2p_3+b-2)
	\sum_{i=1}^3
	\sum_{\substack{d\leqslant X^{\xi_2}\\p_i\mid d}}
	\frac1{\varphi(d)}
	\\
	\ll & \,\,
	X^{\gamma-1-1/u}\log X
	\sum_{k\asymp X}\tau_3(k)
	\ll X^{\gamma-1/u}(\log X)^3.
\end{align*}
Combining these estimates and using $|\lambda_j^+(d)|\leqslant1$, we obtain
\begin{equation}\label{ps-switched-remainder}
	\sum_{d\mid P(y)}\lambda_j^+(d)
	\bigg(|(\mathscr C_{\mathcal B})_d|
	-\frac{\mathcal X_{\mathcal B}}{\varphi(d)}\bigg)
	\ll X^\gamma(\log X)^{-A},
\end{equation}
uniformly in $\mathcal B$.
The same proposition with the weight supported
at $d=1$ gives
\begin{equation}\label{ps-switched-remainder-d=1}
	|\mathscr C_{\mathcal B}|-\mathcal X_{\mathcal B}
	\ll X^\gamma(\log X)^{-A}.
\end{equation}
Applying Lemma \ref{lemma-well-factorable-sieve} with
$\mathscr C=\mathscr C_{\mathcal B}$, main term $\mathcal X_{\mathcal B}$,
$D=X^{\xi_2}$ and $t=y$, we deduce from
(\ref{ps-switched-remainder}) and (\ref{ps-switched-remainder-d=1}) that
\begin{equation}\label{ps-box-upper-sieve}
	S(\mathscr C_{\mathcal B},\mathscr P,y)
	\leqslant\mathcal X_{\mathcal B}V(y)\big(F(3)+O(\varepsilon_s)\big)
	+O\big(X^\gamma(\log X)^{1-A}\big).
\end{equation}
Taking $A>13$ and summing
(\ref{ps-box-upper-sieve}) over
$\mathcal B\in\mathcal B_2$, we obtain
\begin{align}
	\sum_{\mathcal B\in\mathcal B_2}
	S(\mathscr C_{\mathcal B},\mathscr P,y)
	\leqslant & \,\,
	V(y)\big(F(3)+O(\varepsilon_s)\big)
	\sum_{\mathcal B\in\mathcal B_2}\mathcal X_{\mathcal B}
	+O\big(X^\gamma(\log X)^{-3}\big).
	\label{ps-switched-upper-sieve}
\end{align}

It remains to evaluate the sum of the smooth main terms.
Uniformly for $k\asymp X$, we have
\begin{equation*}
	f_\gamma(k+b-2)=\gamma k^{\gamma-1}+O(X^{\gamma-2}).
\end{equation*}
Since $|I_j|\asymp t(\log X)^{-2}$ and
$\log t\asymp\log X$ for $t\in I_j$, it follows from the
prime number theorem that
\begin{align*}
	\sum_{p\in I_j}1
	=\int_{I_j}\frac{\mathrm dt}{\log t}
	 +O(|I_j|(\log X)^{-2})
	=\big(1+O((\log X)^{-1})\big)
	\int_{I_j}\frac{\mathrm{d}t}{\log t}.
\end{align*}
Since $(p_1p_2p_3)^{\gamma-1}$ varies by a factor
$1+O((\log X)^{-2})$ within each
$\mathcal B$, and each product has at most
$\tau_3(k)$ representations, we obtain
\begin{align}
	\sum_{\mathcal B\in\mathcal B_2}\mathcal X_{\mathcal B}
	= & \,\,\gamma
	\sum_{\mathcal B\in\mathcal B_2}
	\sum_{\substack{p_j\in I_j\\1\leqslant j\leqslant3}}
	(p_1p_2p_3)^{\gamma-1}
	+O\big(X^{\gamma-1}(\log X)^2\big)
	\nonumber\\
	= & \,\,\big(1+O((\log X)^{-1})\big)
	\int_{\bigcup_{\mathcal B\in\mathcal B_2}\mathcal B}
	\frac{\gamma(t_1t_2t_3)^{\gamma-1}}
	{(\log t_1)(\log t_2)(\log t_3)}
	\mathrm{d}t_1\mathrm{d}t_2\mathrm{d}t_3
	+O\big(X^{\gamma-1}(\log X)^2\big).
	\label{ps-switch-prime-integral}
\end{align}
Put
\begin{equation*}
	\alpha_j=\frac{\log t_j}{\log X},\qquad
	s=\alpha_1+\alpha_2+\alpha_3,\qquad
	s_-=\frac{\log(X/2+2)}{\log X},\qquad
	s_+=\frac{\log(X+2)}{\log X}.
\end{equation*}
Then we have
\begin{equation*}
	\frac{\gamma(t_1t_2t_3)^{\gamma-1}}
	{(\log t_1)(\log t_2)(\log t_3)}
	\mathrm{d}t_1\mathrm{d}t_2\mathrm{d}t_3
	=\frac{\gamma X^{\gamma s}}
	{\alpha_1\alpha_2(s-\alpha_1-\alpha_2)}
	\mathrm{d}\alpha_1\mathrm{d}\alpha_2\mathrm{d}s,
\end{equation*}
and the original region becomes
\begin{equation*}
	s_-<s\leqslant s_+,\qquad
	\frac1u\leqslant\alpha_1<\frac1v,\qquad
	\frac1v\leqslant\alpha_2<\frac{s-\alpha_1}{2}.
\end{equation*}
Since $\log\Delta/\log X=(\log X)^{-3}$,
the enlargement of the region contributes
$O(X^\gamma(\log X)^{-3})$ to the integral.
Hence we obtain
\begin{align*}
	&\int_{\bigcup_{\mathcal B\in\mathcal B_2}\mathcal B}
	\frac{\gamma(t_1t_2t_3)^{\gamma-1}}
	{(\log t_1)(\log t_2)(\log t_3)}
	\mathrm{d}t_1\mathrm{d}t_2\mathrm{d}t_3
	\\
	&=\int_{s_-}^{s_+}\gamma X^{\gamma s}
	\int_{1/u}^{1/v}\frac{\mathrm{d}\alpha_1}{\alpha_1}
	\int_{1/v}^{(s-\alpha_1)/2}
	\frac{\mathrm{d}\alpha_2}
	{\alpha_2(s-\alpha_1-\alpha_2)}\mathrm{d}s
	+O\big(X^\gamma(\log X)^{-3}\big).
\end{align*}
Define
\begin{equation}\label{S_2-X-compu-num}
	\mathcal I_2
	=\int_{1/u}^{1/v}\frac{\mathrm{d}\alpha_1}{\alpha_1}
	\int_{1/v}^{(1-\alpha_1)/2}
	\frac{\mathrm{d}\alpha_2}
	{\alpha_2(1-\alpha_1-\alpha_2)}.
\end{equation}
Since $s=1+O((\log X)^{-1})$ for
$s_-\leqslant s\leqslant s_+$, we have
\begin{equation*}
	\int_{1/u}^{1/v}\frac{\mathrm{d}\alpha_1}{\alpha_1}
	\int_{1/v}^{(s-\alpha_1)/2}
	\frac{\mathrm{d}\alpha_2}
	{\alpha_2(s-\alpha_1-\alpha_2)}
	= \mathcal I_2+O\big((\log X)^{-1}\big),
\end{equation*}
and
\begin{align*}
	\int_{s_-}^{s_+}\gamma X^{\gamma s}\mathrm{d}s
	= & \,\,\frac{(X+2)^\gamma-(X/2+2)^\gamma}{\log X}
	\\
	= & \,\,\frac{(1-2^{-\gamma})X^\gamma}{\log X}
	+O\bigg(\frac{X^{\gamma-1}}{\log X}\bigg)
	\\
	= & \,\,\mathcal X\big(1+O((\log X)^{-1})\big).
\end{align*}
Combining these estimates with (\ref{ps-switch-prime-integral})
and (\ref{ps-forward-mass}), we obtain
\begin{equation}\label{ps-switched-mass}
	\sum_{\mathcal B\in\mathcal B_2}\mathcal X_{\mathcal B}
	=\big(1+o(1)\big) \mathcal X \mathcal I_2.
\end{equation}
Finally, it follows from (\ref{V(z)-def}) and Lemma
\ref{lemma-linear-sieve-function} that
\begin{align*}
	V(y)F(3)
	= & \,\,\frac{2\mathfrak S e^{-C_0}}{\log y}
	\cdot\frac{2e^{C_0}}3
	\big(1+O((\log X)^{-1})\big)
	\\
	= & \,\,\frac{4\mathfrak S}{\xi_2\log X}
	\big(1+O((\log X)^{-1})\big).
\end{align*}
Combining this with (\ref{ps-switched-majorant}),
(\ref{ps-switched-upper-sieve}) and (\ref{ps-switched-mass}), we obtain
\begin{align}
	S_2
	\leqslant & \,\,\sum_{\mathcal B\in\mathcal B_2}
	S(\mathscr C_{\mathcal B},\mathscr P,y)
	\nonumber\\
	\leqslant & \,\,
	 (1+o(1)) \mathcal X V(y) \mathcal I_2 \big(F(3)+O(\varepsilon_s)\big)
	+O\big(X^\gamma(\log X)^{-3}\big)
	\nonumber\\
	\leqslant & \,\,(1+o(1))\frac{\mathfrak S\mathcal X}{\log X}
	\bigg(\frac{4\mathcal I_2}{\xi_2}
	+O(\varepsilon_s)\bigg).
	\label{S_2-upp-final}
\end{align}

\subsubsection{Upper Bound Estimate for $S_3$}
By the definition of $\varrho_3(a)$, we have
\begin{align*}
S_3
= & \,\, \sum_{\substack{a\in\mathscr A\\(a,P(X^{1/u}))=1}}
         \sum_{\substack{a=p_1p_2p_3\\ X^{1/v}\leqslant p_1<p_2<p_3}}1
\\
= & \,\, \sum_{X^{1/v}\leqslant p_1<(X+2)^{1/3}}
         \sum_{p_1<p_2<((X+2)/p_1)^{1/2}}
         \sum_{\substack{p_2<p_3\leqslant (X+2)/(p_1p_2)\\
                         p_1p_2p_3>X/2+2\\
                         p_1p_2p_3-2\in\mathscr P}}
                \mathds{1}_\gamma(p_1p_2p_3+b-2).
\end{align*}
Let $\mathcal B_3$ denote the collection of
regions $\mathcal B=I_1\times I_2\times I_3$
from the partition in Section \ref{ps-switching}
for which there exist $t_j\in I_j$ satisfying
\begin{equation*}
	X^{1/v}\leqslant t_1<t_2<t_3,\qquad
	X/2+2<t_1t_2t_3\leqslant X+2.
\end{equation*}
Define $\mathscr C_{\mathcal B}$ and
$\mathcal X_{\mathcal B}$ as in Section
\ref{ps-switching}. Since
$p_1p_2p_3-2>X/2>y$ in the defining sum
for $S_3$, the argument leading to
(\ref{ps-switched-majorant}) gives
\begin{equation*}
	S_3\leqslant
	\sum_{\mathcal B\in\mathcal B_3}
	S(\mathscr C_{\mathcal B},\mathscr P,y).
\end{equation*}
For the above $t_j$, we have
\begin{equation*}
	X^{1/v} t_2^2\leqslant t_1t_2^2<t_1t_2t_3\leqslant X+2,
	\qquad
	X^{1/v}<t_2<\bigg(\frac{X+2}{X^{1/v}}\bigg)^{1/2}.
\end{equation*}
Taking $m=p_1p_3$ and $n=p_2$, with
$M=\Delta^{\ell_1+\ell_3}$ and
$N=\Delta^{\ell_2}$, we obtain
\begin{gather*}
	MN\asymp X,\qquad
	X^{1/v}\ll N\ll X^{(1-1/v)/2},\\
	X^{3/10}\ll\min(M,N)=N\ll X^{0.349}.
\end{gather*}
The coefficients $\alpha$ and $\beta$,
defined as in Section \ref{ps-switching},
satisfy the same divisor bounds, and $\beta$ satisfies
(\ref{ps-sw}). Since $p_j\gg X^{1/u}$,
the argument yielding
(\ref{ps-switched-remainder}) and
(\ref{ps-box-upper-sieve}) applies.
Taking $A>13$ and summing over
$\#\mathcal B_3\ll(\log X)^9$, we obtain
\begin{align*}
	S_3
	\leqslant
	\sum_{\mathcal B\in\mathcal B_3}
	S(\mathscr C_{\mathcal B},\mathscr P,y)
	\leqslant
	V(y)\big(F(3)+O(\varepsilon_s)\big)
	\sum_{\mathcal B\in\mathcal B_3}\mathcal X_{\mathcal B}
	+O\big(X^\gamma(\log X)^{-3}\big).
\end{align*}
With the notation of Section \ref{ps-switching},
the inequalities $X^{1/v}\leqslant t_1<t_2<t_3$ give
\begin{equation*}
	\frac1v\leqslant\alpha_1<\frac{s}{3},
	\qquad
	\alpha_1<\alpha_2<\frac{s-\alpha_1}{2}.
\end{equation*}
Put
\begin{equation}\label{S_3-X-compu-num}
	\mathcal I_3
	=\int_{1/v}^{1/3}\frac{\mathrm{d}\alpha_1}{\alpha_1}
	\int_{\alpha_1}^{(1-\alpha_1)/2}
	\frac{\mathrm{d}\alpha_2}
	{\alpha_2(1-\alpha_1-\alpha_2)}.
\end{equation}
By the prime number theorem and the change
of variables in Section \ref{ps-switching},
the enlargement of the original region
contributes
$O(X^\gamma(\log X)^{-3})$
to the integral. Hence
\begin{align}
	\sum_{\mathcal B\in\mathcal B_3}\mathcal X_{\mathcal B}
	= & \,\,\big(1+O((\log X)^{-1})\big)
	\int_{\bigcup_{\mathcal B\in\mathcal B_3}\mathcal B}
	\frac{\gamma(t_1t_2t_3)^{\gamma-1}}
	{(\log t_1)(\log t_2)(\log t_3)}
	\mathrm{d}t_1\mathrm{d}t_2\mathrm{d}t_3
	+O\big(X^{\gamma-1}(\log X)^2\big)
	\nonumber\\
	= & \,\,\int_{s_-}^{s_+}\gamma X^{\gamma s}
	\int_{1/v}^{s/3}\frac{\mathrm{d}\alpha_1}{\alpha_1}
	\int_{\alpha_1}^{(s-\alpha_1)/2}
	\frac{\mathrm{d}\alpha_2}
	{\alpha_2(s-\alpha_1-\alpha_2)}
	\mathrm{d}s
	+O\big(X^\gamma(\log X)^{-2}\big)
	\nonumber\\
	= & \,\,(1+o(1))\mathcal X\mathcal I_3.
	\label{ps-switched-mass-3}
\end{align}
The last equality follows from
$s=1+O((\log X)^{-1})$ for
$s_-\leqslant s\leqslant s_+$ and
(\ref{ps-forward-mass}).
Since
\begin{equation*}
	V(y)F(3) = (1+O((\log X)^{-1}))\frac{4\mathfrak S}{\xi_2\log X},
\end{equation*}
it follows that
\begin{equation}
	S_3
	\leqslant
	\sum_{\mathcal B\in\mathcal B_3}
	S(\mathscr C_{\mathcal B},\mathscr P,y)
	\leqslant (1+o(1))
	\frac{\mathfrak S\mathcal X}{\log X}
	\bigg(
	\frac{4\mathcal I_3}{\xi_2}
	+O(\varepsilon_s)
	\bigg).
	\label{S_3-upp-final}
\end{equation}

\section{Proofs of Theorems \ref{Theorem-2} and \ref{Theorem-3}}
Combining (\ref{lower-tran-2}),
(\ref{S-lower-final}), (\ref{S_1-upper-final}),
(\ref{S_2-upp-final}) and (\ref{S_3-upp-final}), we obtain
\begin{align}
	\sum_{\substack{X/2<p\leqslant X\\
			\mathds{1}_\gamma(p+b)=1\\
			\Omega(p+2)\leqslant2}}1
	\geqslant & \,\, S-\frac12S_1-\frac12S_2-S_3-O(X^{1-1/u})
	\nonumber\\
	\geqslant & \,\, (1+o(1))\frac{\mathfrak S\mathcal X}{\log X}
	\big(C-O(\varepsilon_s)\big)
	\nonumber\\
	= & \,\, (1+o(1))\frac{\mathfrak S(1-2^{-\gamma})X^\gamma}{(\log X)^2}
	\big(C-O(\varepsilon_s)\big),
	\label{ps-final-count}
\end{align}
where, changing the order of integration and integrating in $\alpha_2$,
we obtain
\begin{align}
	C= & \,\,\frac{2}{\xi_1}
	\log\big((u\xi_1-1)(v\xi_1-1)\big)
	+\frac{2}{\xi_1}
	\int_2^{u\xi_1-2}\frac{\log(r-1)}{r}
	\log\frac{u\xi_1-1}{(r+1)(u\xi_1-r-1)}\,\mathrm{d}r
	\nonumber\\
	& -\frac{2}{\xi_2}
	\int_{1/u}^{1/v}\frac{\log(v(1-t)-1)}{t(1-t)}\,\mathrm{d}t
	-\frac{4}{\xi_2}
	\int_{1/v}^{1/3}\frac{\log((1-2t)/t)}{t(1-t)}\,\mathrm{d}t.
	\label{ps-sieve-constant}
\end{align}
Numerical integration with rigorous error bounds gives $0.00081619<C<0.00081629$.
By choosing $\varepsilon_s>0$ sufficiently small, then for sufficiently
large $X$ in (\ref{ps-final-count}) we obtain
\begin{equation*}
	\sum_{\substack{X/2<p\leqslant X\\
			\mathds{1}_\gamma(p+b)=1\\
			\Omega(p+2)\leqslant2}}1
	\geqslant 0.0008\,\mathfrak S(1-2^{-\gamma})
	\frac{X^\gamma}{(\log X)^2}.
\end{equation*}
For $b=2$, this proves Theorem \ref{Theorem-2}, and for $b=0$
it proves Theorem \ref{Theorem-3}.

\section*{Acknowledgements}

The authors would like to appreciate the referee for his/her patience in refereeing this paper.
This work is supported by Beijing Natural Science Foundation (Grant No. 1242003), and the
National Natural Science Foundation of China (Grant Nos. 12471009, 12301006, 11901566, 12001047).

\raggedbottom

\end{document}